\documentclass[11pt]{article}
\usepackage[margin=1.3in]{geometry}
\usepackage[T1]{fontenc}
\usepackage{lmodern}
\usepackage{amsmath,amssymb,amsthm,mathtools,mathrsfs}
\usepackage{microtype}
\usepackage{enumitem,needspace}
\usepackage[colorlinks=true,allcolors=blue]{hyperref}
\numberwithin{equation}{section}
\newtheorem{theorem}{Theorem}[subsection]
\renewcommand{\thetheorem}{%
  \ifnum\value{subsection}=0 \thesection\else\thesubsection\fi.\arabic{theorem}}
\newtheorem{lemma}[theorem]{Lemma}
\newtheorem{proposition}[theorem]{Proposition}

\theoremstyle{remark}

\setlist[enumerate]{label=\textup{(\arabic*)},leftmargin=*,itemsep=6pt}
\newcommand{\HH}{\mathbb H}
\newcommand{\R}{\mathbb R}
\newcommand{\A}{\mathcal A}
\newcommand{\G}{\mathcal G}
\newcommand{\C}{\mathbb C}
\newcommand{\K}{\mathcal K}
\newcommand{\cP}{\mathcal P}
\newcommand{\HS}{\mathsf H}
\newcommand{\sS}{\mathfrak s}
\newcommand{\D}{\mathcal D}
\newcommand{\dd}{\,d}
\newcommand{\pc}{p_{\rm c}}
\newcommand{\ps}{p_{\rm S}}
\newcommand{\eps}{\varepsilon}
\newcommand{\Lap}{\Delta_H}
\newcommand{\Sph}{\mathbb S}
\newcommand{\av}[1]{\langle #1\rangle}

\allowdisplaybreaks[2]
\hypersetup{pdftitle={Isolated singularities of the CR Yamabe equation on the Heisenberg group II},pdfauthor={Meiqing Xu and Hui Yang}}
\title{\bfseries Isolated singularities of the CR Yamabe equation on the Heisenberg group II}
\author{Meiqing Xu \and Hui Yang}
\date{\today}
\begin{document}
\maketitle
\begin{abstract}
This paper continues our previous work \cite{XY} on isolated singularities of positive solutions to the CR Yamabe equation and its subcritical counterparts on the Heisenberg group. We establish the precise asymptotic behavior of solutions near a nonremovable isolated singularity. The key step is to establish the cylindrical symmetry and complete classification of global singular solutions on \(\mathbb{H}^n\setminus\{0\}\). We develop a positive kernel comparison method that establishes cylindrical symmetry in both the critical and subcritical cases. The key ingredient is a strict comparison inequality for iterated potentials, which yields geometric decay of transverse derivatives.



\end{abstract}

\section{Introduction}\label{sec:introduction}
In this paper, we continue our previous study \cite{XY} on isolated singularities of the CR Yamabe equation on the Heisenberg group and of its subcritical counterparts. We follow the conventions of \cite{XY}.
The Heisenberg group
$\HH^n=\C^n\times\R$, $n\ge1$, has the group law
\[
 (z,t)\circ(w,s)=(z+w,t+s+2\operatorname{Im}(z\cdot\overline w)).
\]
Writing $z_j=x_j+i y_j$, we set
\[
 X_j=\partial_{x_j}+2y_j\partial_t,\qquad
 Y_j=\partial_{y_j}-2x_j\partial_t,\qquad
 \Delta_H=\sum_{j=1}^n(X_j^2+Y_j^2).
\]
The homogeneous dimension, dilations and Kor\'anyi gauge are
\[
 Q=2n+2,\qquad \delta_r(z,t)=(rz,r^2t),\qquad
 \rho(z, t)=(|z|^4+t^2)^{1/4}.
\]
Set $B_r=\{(z, t): \rho(z, t) <r\}$ and
$B_r(a)=\{\xi:\rho(a^{-1}\circ\xi)<r\}$. We study the equation
\begin{equation}\label{eq:equation}
-\Delta_H u=u^p,\qquad u>0\quad\text{in }B_1\setminus\{0\},
\end{equation}
where $p_S< p\leq p_c$, and
\[
p_S=\frac{Q}{Q-2},\qquad p_c=\frac{Q+2}{Q-2}.
\]
When $p=\pc$, equation \eqref{eq:equation} prescribes positive constant
Tanaka--Webster scalar curvature in the standard CR conformal class,
after a constant normalization \cite{JL87,JL88}. For the classification of positive entire solutions to equation \eqref{eq:equation} and the existence of singular solutions, see \cite{Afe1,Afe2,CLMR,Li,LLM,MO,PV2025,WeiWu2023} and the references therein. Here solutions are understood to be positive locally bounded weak solutions in \(B_1\setminus\{0\}\), and they are smooth by the Harnack inequality and interior regularity \cite{CDG,F75,FS}. A singularity is removable if the solution extends to a smooth positive solution across the origin. For \(1<p\le p_S\), the asymptotic behavior of solutions to \eqref{eq:equation} near the origin has already been characterized in \cite{XY}. For \(p_S<p\le p_c\), we prove that either the singularity is removable or there exist constants \(c,C>0\) such that
\begin{equation}\label{estim26}
c\rho(\xi)^{-\frac{2}{p-1}}\le u(\xi)\le C\rho(\xi)^{-\frac{2}{p-1}},
\qquad 0<\rho(\xi)<1/2.
\end{equation}
Building on these bounds, this paper further describes the asymptotic behavior of solutions. A key step in determining the precise asymptotics is to classify all positive solutions on $\HH^n\setminus\{0\}$ with a nonremovable singularity at the origin.

To state our first result, we introduce some notation. Let $U(n)$ denote the group of $n\times n$ unitary matrices.
A function $u$ is said to be \emph{cylindrically symmetric} if
\[
 u(Az,t)=u(z,t)\qquad\text{for all } A\in U(n),
\]
or equivalently, if $u$ depends only on $|z|$ and $t$.
 For $\xi=(z,t)\neq0$, introduce
the cylindrical coordinates
\begin{equation}\label{eq:coord}
 s=|z|^2,\qquad R=\rho^2,\qquad x=\log R,\qquad
 s=R\sin\theta,\quad t=R\cos\theta,\quad 0\leq\theta\leq\pi.
\end{equation}
We write a cylindrically symmetric solution in the form
\[
 u(\xi)=\rho(\xi)^{-\alpha}W(x,\theta) \quad  \text{with } \alpha=\frac{2}{p-1}.
\]
Under this transformation, dilations of $u$ correspond to
translations of $W$ in the $x$-variable. We call $W$ a
\emph{stationary profile} if it is independent of $x$, and a
\emph{Delaunay-type profile} if it is nonconstant and periodic
in $x$. For $\ps<p\leq\pc$, set
\[
 b=\frac{1}{p-1},\qquad
 a(\theta)=\sin^n\theta,\qquad
 d(\theta)=\frac14\sin^{n-1}\theta.
\]
The stationary profiles satisfy the angular equation
\begin{equation}\label{eq:angular-intro}
 -(a\Phi')'+b(n-b)a\Phi=d\Phi^p,
 \qquad 0<\theta<\pi.
\end{equation}
A solution of \eqref{eq:angular-intro} is called regular if it
extends smoothly to both endpoints in the one-sided sense. Let $\Gamma(\xi)=c_Q\rho(\xi)^{2-Q}$ denote the positive
fundamental solution of $-\Delta_H$, normalized by
$-\Delta_H\Gamma=\delta_0$. Our first result gives a complete classification of global
singular solutions in both the subcritical and critical cases, without any symmetry assumption.

\begin{theorem}\label{thm:global}
Let $1<p\le\pc$ and let $u$ be a positive solution of
\begin{equation}\label{pde}
             -\Delta_Hu=u^p\quad\text{in }\HH^n\setminus\{0\}.
\end{equation}
Suppose that $u$ has a nonremovable singularity at the origin. Then $p>p_S$, and $u$  is cylindrically symmetric and even in $t$.
For each $\ps<p\le\pc$, equation \eqref{eq:angular-intro} has exactly
one positive regular solution $\Phi_p$.
\begin{enumerate}
\item If $\ps<p<\pc$, then $\rho^\alpha u-\Phi_p(\theta)\to0$ uniformly
as $\rho\to0$. Exactly one of the following alternatives holds.
\begin{align*}
 &\textup{(i)}  ~ u(\xi)=U_p(\xi):=\rho(\xi)^{-\alpha}\Phi_p(\theta(\xi))
       \quad\text{for } \xi \in \HH^n\setminus\{0\}; \\
 &\textup{(ii)}  ~ u^p\in L^1(\HH^n),\qquad
   \lim_{\rho(\xi)\to\infty}\frac{u(\xi)}{\Gamma(\xi)}
                  =\int_{\HH^n}u^p\dd\xi =M \in(0,\infty).
\end{align*}
For each prescribed mass
$M= \int_{\HH^n}u^p\dd\xi\in(0,\infty)$, there is exactly one solution
of the second type.

\item If $p=\pc$, then
\[
           u(\xi)=\rho(\xi)^{-n}W(2\log\rho(\xi)+\tau,\theta(\xi)).
\]
Either $W=\Phi_{\pc}$ or $W=W_\gamma$ for a unique member of a
one-parameter family of nonconstant Delaunay-type profiles,
$0<\gamma<\gamma_*$.
Each $W_\gamma$ is even in $x$ and symmetric about $\theta=\pi/2$.
For each angle it decreases strictly from its maximum at $x=0$ to
its minimum at $x=T_\gamma/2$, where $T_\gamma$ is its least period.
For a nonconstant profile the phase $\tau$ is unique modulo $T_\gamma$.
The Hamiltonian
\begin{equation}\label{eq:intro-H}
 \mathscr H(W)=\int_0^\pi
 \left\{\frac a2(W_\theta^2+b^2 W^2-W_x^2)
       -\frac{d}{p+1}W^{p+1}\right\}\dd\theta
\end{equation}
is independent of $x$ and increases strictly with $\gamma$ from
$0$ to $\mathscr H(\Phi_{\pc})$. The parameter $\gamma$ is the minimum of a fixed weighted angular
projection defined in Section~\ref{sec:dglobal}.
\end{enumerate}
\end{theorem}

When $p=p_c$, the classification of global singular solutions in Theorem \ref{thm:global} \textup{(2)} was also proved by Liao--Zhou \cite{LZ} in concurrent work. Our proof is independent of theirs, and the approach for obtaining cylindrical symmetry is different. Liao and Zhou \cite{LZ} construct a nonlinear extension
to the complex unit ball with plurisubharmonic logarithm and
derive a factorization of the associated linearized quadratic
form into two nonnegative squares and a curvature term.
The vanishing of this quadratic form on the transverse complex
derivatives, together with a rigidity argument for the equality
case, yields cylindrical symmetry. Our approach proceeds through a comparison principle for positive potentials and an iterative contraction argument. A homogeneous lifting and a constant-coefficient commutation identity allow us to establish the Hessian positivity for linear potentials. We then derive a strict comparison inequality that yields geometric decay of transverse derivatives along the iteration, thereby establishing cylindrical symmetry through integration along chords. This argument avoids the construction of a nonlinear extension and the classification of the equality case, and applies in a unified way to both the subcritical and critical regimes.

Once cylindrical symmetry is established, we need to classify positive solutions of a two-dimensional PDE. For $p=p_c$, our approach is inspired by the two-dimensional reduction of Jin, Liao, and Xiong \cite{JLX} and the Hamiltonian
variation argument of Wei and Yang \cite{WY}.
While Liao and Zhou \cite{LZ} employ a weighted angular
mean and an associated flux inequality, we combine a spectral
projection associated with a Jerison--Lee bubble with an
invariant cone argument to establish uniqueness from two
scalar Cauchy data. We then use the minimum of this projection as a global
parameter to classify all periodic profiles up to translation.
For $\ps<p<\pc$, we use a monotonicity formula, compactness,
and the uniqueness of the positive stationary profile to
identify the limits of $W$ as $x\to\pm\infty$. To establish uniqueness for a prescribed mass $M$, we
combine the spectral gap and invariant cone argument with a local
asymptotic expansion of the difference of the Kelvin transforms
of two solutions.

For the Yamabe equation in $\mathbb R^N$, Caffarelli, Gidas,
and Spruck \cite{CGS} proved that every positive solution with
a nonremovable isolated singularity is asymptotic to a Delaunay-type solution near the singularity. Korevaar, Mazzeo, Pacard, and
Schoen \cite{KMPS} subsequently refined this result by establishing
a power rate of convergence. On the Heisenberg group, once the estimate
\eqref{estim26} and the classification of global singular
solutions in Theorem~\ref{thm:global} are established, we follow the general strategy of
\cite[Section~4]{KMPS} to derive the precise asymptotics
in the Sobolev critical case. The main difficulty lies in the classification of Jacobi fields,
since the angular dependence of the Delaunay profiles precludes the classical reduction to ordinary differential
equations. While Liao and Zhou \cite{LZ} rely on a quadratic
form estimate on the complex unit ball, we establish coercivity
for functions with zero $U(n)$-average directly on $\mathbb H^n$
through a commutator identity and a strict hyperbolic
gradient estimate.

\begin{theorem}\label{thm:critical-local}
Let $p=\pc$ and let $u$ be a solution of \eqref{eq:equation} with a nonremovable singularity.
Then there exists a unique global singular solution $U$ from
Theorem~\ref{thm:global}\textup{(2)} and a constant $\delta>0$ such that
\begin{equation}\label{eq:crit-asymp}
               u(\xi)=U(\xi)+O(\rho(\xi)^{-n+\delta})
                        \quad\text{as }\xi\to0.
\end{equation}
Equivalently, $\rho^n u$ approaches a Delaunay-type profile
with a fixed phase, or the stationary profile $\Phi_{\pc}$.
\end{theorem}

For the Lane--Emden equation in $\mathbb R^N$ with
$N/(N-2)<p<(N+2)/(N-2)$, Gidas and Spruck \cite{GS}
established the precise asymptotic behavior of positive
solutions near a nonremovable singularity. We next prove the corresponding result on the Heisenberg group.
A fundamental difference from the Euclidean setting is that
the limiting homogeneous profile necessarily has a nontrivial
angular dependence. We identify this profile through the classification in Theorem~\ref{thm:global}. To obtain a power rate of convergence, we establish the
nondegeneracy of the homogeneous profile by deriving a uniform
spectral gap for all nonconstant spherical modes, thereby overcoming the difficulty caused by the mixed derivatives in the sub-Laplacian.

\begin{theorem}\label{thm:sub-local}
Let $p_S<p<\pc$ and let $u$ be a solution of \eqref{eq:equation} with a nonremovable singularity.
Then there exists $\delta=\delta(n,p)>0$ such that
\begin{equation}\label{eq:sub-asymp}
 u(\xi)=\rho(\xi)^{-\alpha}
          \big(\Phi_p(\theta(\xi))+O(\rho(\xi)^\delta)\big) \quad\text{as }\xi\to0,
\end{equation}
where $\alpha=2/(p-1)$ and $\Phi_p$ is the unique regular solution of \eqref{eq:angular-intro} given in Theorem \ref{thm:global} \textup{(1)} .
\end{theorem}

The paper is organized as follows. Theorem~\ref{thm:global} is proved in Section~\ref{sec:global}.
For $\ps<p\le\pc$, radial symmetry in $z$ and evenness in $t$
are established in Section~\ref{sec:sym}. The asymptotic formula at infinity and
the existence of solutions for each $M>0$ in part~\textup{(1)} are proved in
Section~\ref{subsec:subends}, while uniqueness for fixed $M$
is proved in Section~\ref{subsec:fastunique}.
The classification in part~\textup{(2)} is established in
Section~\ref{sec:dham}.
Theorems~\ref{thm:critical-local} and~\ref{thm:sub-local}
are proved in Sections~\ref{sec:critical} and~\ref{sec:subasymptotics},
respectively.

\section{Classification of global singular solutions}\label{sec:global}

We begin with two facts about subcritical solutions.

\begin{lemma}\label{lem:subcritical}
Let $1<p<\pc$. Every positive solution of \eqref{pde} satisfies
the upper bound
\begin{equation}\label{upper}
 u(\xi)\le C\rho(\xi)^{-\alpha}, \qquad \xi\ne0.
\end{equation}
If $1<p\le\ps$, then
\eqref{eq:equation} has no positive solution even in the exterior
domain $\{\xi: \rho(\xi)>1\}$.
\end{lemma}

\begin{proof}
For each $r>0$, the rescaled solution
$u_r(\xi):=r^\alpha u(\delta_r\xi)$ satisfies
$-\Delta_H u_r=u_r^p$ in $\HH^n\setminus\{0\}$. Cover
$\{1/2\le\rho\le2\}$ by finitely many balls $B$ with $0\notin 4B$.
Since the sub-Laplacian in \cite{MO} is $\Delta_H/2$, we apply
the estimate of Ma and Ou \cite{MO}
to $(4n^2)^{-1/(p-1)}u_r$ on each ball and obtain
\[
 \int_{1/2<\rho<2}u_r^{3p-\pc}\dd\xi\le C(n,p).
\]
Thus $u_r^{p-1}$ is bounded in $L^{(3p-\pc)/(p-1)}$ on this annulus.
Since $(3p-\pc)/(p-1)>Q/2$, Harnack's inequality \cite{CDG}
for $-\Delta_H u_r=u_r^{p-1}u_r$ and the above estimate give
$\sup_{\rho=1}u_r\le C\inf_{3/4<\rho<5/4}u_r\le C(n,p)$.
Since $r>0$ is arbitrary, \eqref{upper} follows.

Now suppose that $1<p\le\ps$ and that $u$ is a positive solution
of \eqref{eq:equation} in $\{\rho>1\}$. Comparing $u$ with
$c(\rho^{2-Q}-L^{2-Q})$ in $2<\rho<L$ for small fixed $c>0$ and
letting $L\to\infty$, we obtain $u\ge c\rho^{2-Q}$ for $\rho\ge2$.
Let $0\le\chi_R\le1$ be a smooth cutoff supported in $2<\rho<2R$
and equal to one on $3\le\rho\le R$, with the inner cutoff fixed
and the outer one obtained by dilation. Taking an integer
$k>2p/(p-1)$ and using Young's inequality, we have
\[
 \int u^p\chi_R^k
  =-\int u\Delta_H(\chi_R^k)
  \le \tfrac12\int u^p\chi_R^k+C\big(1+R^{Q-2p/(p-1)}\big).
\]
Here $|\Delta_H(\chi_R^k)|\le CR^{-2}\chi_R^{k-2}$ on $R<\rho<2R$
and $|\Delta_H(\chi_R^k)|\le C\chi_R^{k-2}$ on $2<\rho<3$.
Since $Q-2p/(p-1)\le0$, letting $R\to\infty$ yields
$\int_{\rho>3}u^p<\infty$. This contradicts the lower bound for
$u$, since $p(Q-2)\le Q$.
\end{proof}

\subsection{Radial symmetry in \texorpdfstring{$z$}{z} and evenness in \texorpdfstring{$t$}{t}}\label{sec:sym}

We first prove that $u$ is radially symmetric in $z$. We then use
the resulting equation in $|z|^2$ and $t$ to show that $u$ is even
in $t$.

\begin{proposition}\label{main}
Under the hypotheses of Theorem~\ref{thm:global} one has
$u(Az,t)=u(z,t)$ for every $A\in U(n)$.
\end{proposition}

By Lemma~\ref{lem:subcritical}, we may assume that $\ps<p\le\pc$.
For fixed $t$ and $q>0$, we compare the values of $u^p$ on the sphere
$|z|^2=q$ by integrating the gradient of an extension along chords
of the ball $|z|^2<q$. We first express $u$ as a potential.
For $k\in\{n,n+2\}$, let $\A_k=-\Delta_{\HH^k}/4$. We use the
fundamental solution of $\A_k$ and the associated potential \cite{F73},
\[
 \Gamma_k=\mathfrak c_k\rho^{-2k},\qquad
 \mathfrak c_k=\frac{2^{k-2}\Gamma(k/2)^2}{\pi^{k+1}},\qquad
 \G_k g(\xi)=\int_{\HH^k}\Gamma_k(\eta^{-1}\circ\xi)g(\eta)\dd\eta .
\]
In particular, $\Gamma=\Gamma_n/4$.

\begin{lemma}\label{lem:representation}
Let $u$ be a global singular solution of \eqref{pde} with $\ps<p\le\pc$.
Then $u$ satisfies \eqref{upper} and, if $p=\pc$, the lower bound
\begin{equation}\label{lower}
 u(\xi)\ge c\rho(\xi)^{-n}
\end{equation}
holds. Moreover,
\[
 \A_n u=\tfrac14 u^p\quad\text{in }\mathcal D'(\HH^n),\qquad
 u=\tfrac14\G_n(u^p)\quad\text{in }\HH^n\setminus\{0\}.
\]
\end{lemma}

\begin{proof}
The bounds follow from Lemma~\ref{lem:subcritical} for $p<\pc$
and from \cite[Corollary~1.1]{XY} for $p=\pc$.
Since $\alpha p=\alpha+2<Q$, we have $u^p\in L^1_{\rm loc}(\HH^n)$.
By \eqref{upper}, cutting off a test function at $\rho\asymp\eps$
produces an error bounded by
$C\eps^{-2}\int_{B_{2\eps}}u+C\int_{B_{2\eps}}u^p
=O(\eps^{Q-2-\alpha})$. Thus $\A_n u=\tfrac14 u^p$ across the origin.
By scaling and integrability at zero, at the pole and at infinity,
$\G_n(\rho^{-\alpha-2})\le C\rho^{-\alpha}$. Hence $u-\tfrac14\G_n(u^p)$ is
$\A_n$-harmonic on $\HH^n$ and tends to zero at infinity, so it
vanishes identically.
\end{proof}

Until the end of the proof of Proposition~\ref{main}, the symbols
$s$ and $x$ have meanings different from those in
\eqref{eq:coord}. For $P=(z,\zeta,t)\in\HH^{n+2}$, $\zeta\in\C^2$, set
\[
 s=|\zeta|^2,\qquad x=(z,t,s),\qquad
 w=q+ir=|z|^2+s-it,\qquad N(P)=|w|^{1/2}.
\]
For functions radial in $\zeta$,
angular integration gives $dP=\pi^2s\dd x$.

\begin{lemma}\label{lem:lift}
Let $L=\A_n-s(\partial_{ss}+\partial_{tt})$, with $\A_n$ acting at
fixed $s$. For every smooth function $g=g(z,t,s)$,
\begin{equation}\label{lift}
 \A_{n+2} g=Lg-2\partial_s g,\qquad L(sg)=s\A_{n+2} g.
\end{equation}
If $V\ge0$ is smooth on $\{s>0\}$ and $\A_{n+2} V\ge h\ge0$ there
for a continuous function $h$, then $V\ge\G_{n+2} h$ on $\{s>0\}$.
\end{lemma}

\begin{proof}
Since $g$ is radial in $\zeta$, we have
$\A_{n+2} g=\A_n g-\tfrac14\Delta_\zeta g-sg_{tt}$.
Substituting $\Delta_\zeta g=4sg_{ss}+8g_s$ gives the first
identity in \eqref{lift}. The second follows by the product rule.

Let $h_0\in C_c^\infty(\{s>0\})$ satisfy $0\le h_0\le h$.
Since $\zeta\in\C^2$, $s^{-1}=|\zeta|^{-2}$ is $\A_{n+2}$-harmonic for $s>0$.
As $\G_{n+2} h_0$ is bounded and vanishes at infinity, $\eps(1+s^{-1})$
dominates it near $s=0$ and at infinity. The minimum principle gives
$V+\eps(1+s^{-1})\ge\G_{n+2} h_0$. Let $\eps\downarrow0$ and then
approximate $h$ from below to obtain $V\ge\G_{n+2} h$.
\end{proof}

Given an extension $S$ of $u^p/4$, we seek an extension $A$ of $u$ satisfying $LA=S$.
For $\eta=(b,\tau)$ put $d_\eta=w+|b|^2+i\tau-2z\cdot\bar b$ and set
\begin{equation}\label{map}
 F_0(x)=\frac{\mathfrak c_n}{4}\int_{\HH^n}|d_\eta(x)|^{-n}u(\eta)^p\dd\eta,\qquad
 \cP S=F_0+s\,\G_{n+2}(S/s).
\end{equation}
Set $Z_0=N^{-\alpha}/s$.

\begin{lemma}\label{lem:potential}
The weight $Z_0$ satisfies
\begin{equation}\label{Z}
 \G_{n+2}(Z_0^{2-1/p})\le C_0 Z_0 .
\end{equation}
Let $0<S\le CN^{-\alpha p}$ be
smooth for $s>0$ and continuous up to $s=0$ away from the origin,
with trace $u^p/4$. Then $\cP S$ is smooth for $s>0$ and satisfies
\[
 L(\cP S)=S,\qquad F_0\le\cP S\le CN^{-\alpha}.
\]
Moreover, $\cP S$ extends continuously to $s=0$ away from the
origin with trace $u$.
\end{lemma}

\begin{proof}
Write $d_\eta=v_1+iv_2$ and put $v=(v_1,v_2)$. Then
$Lh(v)=-v_1\Delta h(v)-nh_{v_1}(v)$, so $LF_0=0$.
At $s=0$, $|d_\eta|=\rho(\eta^{-1}\circ\xi)^2$, where $\xi=(z,t)$.
By Lemma~\ref{lem:representation}, $F_0(z,t,0)=u(z,t)$ for $\xi\ne0$.
Monotonicity in $s$ and continuity of $u$ give $F_0\to u$ locally
uniformly off zero. By scaling and the bound $u^p\le C\rho^{-\alpha p}$,
we obtain $F_0\le CN^{-\alpha}$.

Set $\gamma=\alpha+2/p$ and
$W_0=s^{1/p-1}N^{-\gamma}=Z_0(s/N^2)^{1/p}\le Z_0$. The product rule gives
\begin{align*}
 \A_{n+2} W_0
 &=\frac{p-1}{p^2}Z_0^{2-1/p}
   +\frac{\gamma}{2}\left(n-\frac{\alpha}{2}+\frac1p\right)
               q s^{1/p-1}N^{-\gamma-4}\ge\frac{p-1}{p^2}Z_0^{2-1/p}.
\end{align*}
Here we used $\A_{n+2} N^{-\gamma}=\gamma(Q+2-\gamma)qN^{-\gamma-4}/4$,
$\partial_sN^{-\gamma}=-(\gamma/2)qN^{-\gamma-4}$ and
$n-\alpha/2+1/p>0$ since $\alpha<2n$.
By Lemma~\ref{lem:lift}, $\G_{n+2}(Z_0^{2-1/p})\le p^2 W_0/(p-1)$,
which proves \eqref{Z}. Since $S/s\le CN^{-\alpha p}/s\le CZ_0^{2-1/p}$,
we obtain
\begin{equation}\label{potential}
       0\le\cP S-F_0\le C s W_0
         =C N^{-\alpha}(s/N^2)^{1/p}.
\end{equation}
This gives the desired trace. Choose smooth compactly supported
approximations $0\le h_j\uparrow S/s$ in $\{s>0\}$. Applying
\eqref{lift} to $\G_{n+2} h_j$ and passing to the limit by \eqref{potential},
we obtain $L\cP S=S$ in distributions for $s>0$.
Interior smoothness follows by ellipticity.
\end{proof}

We use one extra pair of real variables to commute derivatives without variable coefficients. For
$X=(a,Z,W)\in\C\times\C^n\times\C$, $a\ne0$, set
\[
 \sS=\operatorname{Re}(a\bar W)-|Z|^2,\qquad
 \D=\nabla_a\cdot\nabla_W-\tfrac14\Delta_Z,\qquad
 \HS_v=\partial_v^2+\partial_{iv}^2 .
\]
Here $\partial_v$ denotes the real directional derivative along
a constant vector $v$. When $a=1$, $Z=z$ and $W=w$, we have
$\sS=s$. For a function $G$ of $x$ let
\[
 G^{[\ell]}(X)=|a|^{-\ell}
 G\big(Z/a,-\operatorname{Im}(W/a),\sS/|a|^2\big).
\]
Then $G^{[\ell]}$ is homogeneous of degree $-\ell$ and invariant
under simultaneous rotations. At $a=1$ we have
\begin{equation}\label{chart}
 \D G^{[\ell]}=(L+(n-\ell)\partial_s)G .
\end{equation}
Indeed, in the variables $(z,q,r)$ the left-hand side equals
$-\Delta_zG/4-(z\cdot\nabla_z+\ell)G_q-(iz\cdot\nabla_z)G_r
-q\Delta_w G$. Substituting $s=q-|z|^2$, $t=-r$ gives \eqref{chart}.

The following identity expresses the second derivatives of the
potential in terms of those of its source.

\begin{lemma}\label{transfer}
Let $S$ be as in Lemma~\ref{lem:potential} and put $A=\cP S$.
Fix a constant vector $v$ and suppose that
$\HS_v S^{[n+2]}\ge0$ on $\{\sS>0,\ a\ne0\}$. Then at $a=1$,
\begin{equation}\label{green}
 \HS_v A^{[n]}=\G_{n+2}\big(\HS_v S^{[n+2]}\big).
\end{equation}
\end{lemma}

\begin{proof}
Write $b=(\partial_v\sS)^2+(\partial_{iv}\sS)^2$. Direct differentiation gives
\[
 [\D,\sS]=X\cdot\nabla_X+n+2,\qquad [\D,b]=[\HS_v,\sS],\qquad [\D,\HS_v]=0 .
\]
Here the second identity follows from
$[\D,\partial_v\sS]=\partial_v$ and the same formula for $iv$.
The point is that the term arising from the trace of $A$ cancels
when we commute $\D$ with $\HS_v$ and multiply by $\sS$.

In $\{a\ne0\}$, denote by $\underline A,\underline S$ the zero
extensions of $A^{[n]}$ and $S^{[n+2]}$ from $\{\sS>0\}$.
Let $U,V$ be their traces extended independently of $s$ with the
same degrees. Since $\delta=\delta_0(\sS)=|a|^{-2}\delta_0(s)$
in the coordinates $(a,z,t,s)$ and $\alpha+2<Q$, both $\delta U$
and $\delta V$ are well defined. We have
\[
 \D\underline A=\underline S+\delta U,\qquad
 \D(\delta U)=\delta V .
\]
In fact, for $G$ homogeneous of degree $-n$,
$\D(\eta(\sS)G)=\eta\D G+(\sS\eta)''G$. Take
$\eta=\eta_0(\sS/\eps)$, where $\eta_0$ increases smoothly from
zero to one on $(1,2)$. Since $(\sS\eta)'$ is zero for $\sS<\eps$
and one for $\sS>2\eps$, we have $\int_0^\infty(\sS\eta)''\dd\sS=1$.
By scaling, $\|(\sS\eta)''\|_{L^1}\le C$ uniformly in $\eps$.
The traces converge in $L^1_{\rm loc}$
even at zero by $N\ge\rho$ and $\alpha+2<Q$. Letting $\eps\downarrow0$
gives the first identity. By Lemma~\ref{lem:representation}, $\A_n u=\tfrac14 u^p$
holds in the sense of distributions across the origin. The second
identity now follows from \eqref{chart} and $\sS\delta''+2\delta'=0$.

We next show that
\begin{equation}\label{cancel}
 \D\big(\sS \HS_v\underline A+b\delta U\big)
    =\sS \HS_v\underline S+b\delta V
    =\mathbf1_{\{\sS>0\}}\sS \HS_v S^{[n+2]} .
\end{equation}
By homogeneity, $(X\cdot\nabla_X+n+2)\HS_v\underline A=0$. The first equality
follows since $\sS \HS_v(\delta U)+[\D,b](\delta U)=\HS_v(\sS\delta U)=0$.
For the second, integrate $\HS_v S^{[n+2]}$ against
$\sS\eta(\sS)\varphi$ for a nonnegative test function $\varphi$.
After two integrations by parts the term containing $(\sS\eta)''$
converges to $\langle b\delta V,\varphi\rangle$ as above. The other
terms converge by dominated convergence, while the original integral
converges monotonically since $\HS_v S^{[n+2]}\ge0$.

Since $\G_{n+2}$ commutes with the action of $U(2)$ on $\zeta$,
both sides of \eqref{green} are radial in $\zeta$.
Thus it suffices to take
$0\le\varphi\in C_c^\infty(\{s>0\})$ radial in $\zeta$. Set
$\psi_R=\chi(N/R)\G_{n+2}\varphi$, where $\chi$ is smooth and nonincreasing,
equal to one on $[0,1]$ and zero on $[2,\infty)$. By radial
smoothness in $\zeta$, $\psi_R$ extends smoothly across $s=0$.
Test \eqref{cancel} with $\psi_R^{[n+2]}\omega(\log|a|)/(2\pi)$,
where $\omega\in C_c^\infty(\R)$ has integral one.
Writing $a=l e^{i\vartheta}$, the volume element in these
coordinates is $l^{2n+4}\dd\log l\dd\vartheta\dd x$.
The total degree $-2n-4$ cancels the power of $l$. All terms containing a
derivative of $\omega$ integrate to zero, since the remaining
factors are independent of $\log l$. Also $\HS_v$ and $b$ are invariant
under simultaneous rotations. Hence, by \eqref{chart}, with
$k=\A_{n+2}\psi_R$,
\[
 \int A\,\HS_v(\sS k^{[n+4]})|_{a=1}\dd x+
 \int_{\HH^n} b|_{a=1,s=0}\,u k|_{s=0}\dd\xi
 =\int s\psi_R\, \HS_v S^{[n+2]}\dd x .
\]
For large $R$, $k=\varphi+k_R$, where $k_R$ is supported in
$R<N<2R$. There $\G_{n+2}\varphi=O(R^{-Q-2})$ and $k_R=O(R^{-Q-4})$,
with the same bounds for derivatives in the rescaled variables.
Thus $\HS_v(\sS k_R^{[n+4]})|_{a=1}=O(R^{-Q-2})$, since differentiation
in $a$ has bounded coefficients in these variables. As $b=O(R^4)$
and the volumes with respect to $\dd x$ and $\dd\xi$ are of orders
$R^{Q+2}$ and $R^Q$, both errors are $O(R^{-\alpha})$.
For $k=\varphi$ the boundary term vanishes and the same cutoff in
$a$ allows us to transfer $\HS_v$ to $A^{[n]}$. Letting $R\to\infty$,
we obtain
\[
 \int s\varphi\,\HS_v A^{[n]}\dd x
     =\int s(\G_{n+2}\varphi)\,\HS_v S^{[n+2]}\dd x .
\]
By symmetry of the kernel with respect to $dP=\pi^2s\dd x$,
\eqref{green} holds almost everywhere. Near the pole the kernel
is locally integrable. Away from it we compare with the kernel
at a point where the integral is finite. This gives continuity
and proves \eqref{green} everywhere.
\end{proof}

\begin{proof}[Proof of Proposition~\ref{main}]
For $w=q-it$, $q>0$, write $G(z,w)=G(z,t,q-|z|^2)$. We take
$\nabla_z$ and $M=\Delta_z/4$ with $w$ fixed. Let
\[
 A_0=F_0,\qquad S_j=A_j^p,\qquad A_{j+1}=\cP(S_j/4),\quad j\ge0.
\]
We shall show that $S_j=u^p$ on $|z|^2=q$ and estimate $\nabla_z S_j$
in $|z|^2<q$.

We first show that if $g=G^{[\ell]}>0$, $\ell>0$, satisfies
$\HS_v g\ge0$ for every $v$, then $\HS_v\log g\ge0$ for every $v$, i.e.,
\begin{equation}\label{cs}
 (\partial_v g)^2+(\partial_{iv}g)^2\le g\,\HS_v g.
\end{equation}
Fix $X$ and $v$. For $\tau\in\C$ near zero, set
\[
 h(\tau)=g(e^{c\tau}(X+\tau v))
 =e^{-\ell\operatorname{Re}(c\tau)}g(X+\tau v),\qquad
 c=\frac{\partial_vg(X)-i\partial_{iv}g(X)}{\ell g(X)}.
\]
For the holomorphic map $\Psi(\tau)=e^{c\tau}(X+\tau v)$, the chain
rule gives $\Delta h(\tau)=\HS_{\Psi'(\tau)}g(\Psi(\tau))\ge0$.
By the choice of $c$, $\nabla h(0)=0$. Since $\operatorname{Re}(c\tau)$
is harmonic, $\HS_v\log g(X)=\Delta\log h(0)=\Delta h(0)/h(0)\ge0$.

We next prove by induction that $A_j=u$ at $s=0$ away from zero
and $\HS_v A_j^{[n]}\ge0$ for every $v$ when $\sS>0$ and $a\ne0$.
For $j=0$ the first assertion follows from \eqref{map} and
Lemma~\ref{lem:representation}. The kernel in $F_0^{[n]}$ is a
positive multiple of $|P_\eta|^{-n}$, where
$P_\eta=W-2Z\cdot\bar b+a(|b|^2+i\tau)$. Since $P_\eta$ is complex
linear, $\HS_v|P_\eta|^{-n}=n^2|\partial_v P_\eta|^2|P_\eta|^{-n-2}\ge0$.
Suppose the assertions hold for $A_j$. Then $S_j=u^p$ at $s=0$ and
\[
 \log S_j^{[n+2]}=p\log A_j^{[n]}+(np-n-2)\log|a|.
\]
By \eqref{cs} and $\HS_v\log|a|=0$, we have
$\HS_v\log S_j^{[n+2]}\ge0$ for every $v$. The chain rule then
gives $\HS_v S_j^{[n+2]}\ge0$. In particular $MS_j\ge0$.
By the maximum principle and \eqref{upper},
$S_j\le\max_{|b|^2=q}u(b,t)^p\le CN^{-\alpha p}$, since $N=|w|^{1/2}$.
Applying Lemmas~\ref{lem:potential} and~\ref{transfer} to $S_j/4$,
we obtain $A_{j+1}=u$ at $s=0$ and $\HS_v A_{j+1}^{[n]}\ge0$
at $a=1$, hence at any $a\ne0$ by homogeneity and rotation invariance.
Moreover, $A_j\le CN^{-\alpha}$ and $A_{j+1}\ge A_j$ for all $j$.
The latter follows from $A_1\ge F_0$ and the positivity of the kernel.

Let $m_j=MA_j$ and $\K_j g=\frac{p^2}{4}\G_{n+2}(A_j^{p-1} g)$.
Summing \eqref{cs} over the $Z$ directions at $a=1$ gives
$|\nabla_z A_j|^2\le4A_jm_j$. Thus
\[
 MS_j=p A_j^{p-1}m_j+\tfrac{p(p-1)}4 A_j^{p-2}|\nabla_z A_j|^2
 \le p^2 A_j^{p-1} m_j.
\]
By \eqref{green}, we have
\begin{equation}\label{direct}
 0\le m_{j+1}=\tfrac14\G_{n+2}(MS_j)\le\K_j m_j .
\end{equation}
We shall prove that for some $\lambda>1$ independent of $j$,
\begin{equation}\label{pair}
 S_{j+1}\ge\lambda\K_j S_j .
\end{equation}
For this purpose write $S=S_j$, $A=A_{j+1}$, $T=S_{j+1}$,
$\phi=\log A$ and set
\[
 \mathcal R=-L\phi-n\phi_s,\qquad
 \mathcal E=|\nabla_H\phi|^2/4+s(\phi_s^2+\phi_t^2),
\]
where the horizontal derivatives are taken at fixed $s$.
Let $e_\ell$ be the real coordinate vector in the $z_\ell$ direction and
$v_\ell=(0,e_\ell,2\bar z_\ell)$. We have
\begin{equation}\label{curv}
 \mathcal R=\tfrac14\sum_{\ell=1}^n\HS_{v_\ell}\log A^{[n]}
         +s\HS_{(0,0,1)}\log A^{[n]}
         \ge s\Delta_w\phi\ge0 .
\end{equation}
Indeed, fixing $v_\ell$ at the point under consideration, the first
derivatives along $v_\ell,iv_\ell$ agree there with $X_\ell,Y_\ell$. For the
second derivatives the term $-|z|^2$ in $s=q-|z|^2$ contributes
$-4\phi_s$ to each pair. The inequalities follow from \eqref{cs}.
By Lemma~\ref{lem:potential}, $LA=S/4$. Differentiating $\phi=\log A$
and $T=A^p$, we have $L\phi=S/(4A)+\mathcal E$ and
$\A_{n+2} T/T=pL\phi-p^2\mathcal E-2p\phi_s$. Therefore
\begin{align}
 -n\phi_s&=S/(4A)+\mathcal E+\mathcal R,\label{slope}\\
 \A_{n+2} T&=\frac{p\pc}{4} A^{p-1}S+
       p(\pc-p)T\mathcal E+p(\pc-1)T\mathcal R .\label{gain}
\end{align}
By Lemma~\ref{lem:lift} and $A^{p-1}\ge A_j^{p-1}$, we have
\begin{equation}\label{gain2}
 T\ge\frac{\pc}{p}\K_j S+p(\pc-1)\G_{n+2}(T\mathcal R).
\end{equation}
For $p<\pc$ this gives \eqref{pair} with $\lambda=\pc/p>1$.

It remains to prove that for $p=\pc$, $\G_{n+2}(T\mathcal R)\ge cT$
uniformly in $j$. By \eqref{lower}, integrating over
$1\le\rho(\eta)\le2$ when $N=1$ and scaling gives $F_0\ge cN^{-n}$.
By \eqref{slope} and $S\ge F_0^p$, we obtain
\begin{equation}\label{unif}
 c|w|^{-n/2}\le A\le C|w|^{-n/2},\qquad
 -\phi_q=-\phi_s\ge c/|w|.
\end{equation}
These bounds are unchanged under $A(z,w)\mapsto R^n A(Rz,R^2w)$.
Since $\mathcal R$ scales with degree two, it suffices to prove
$\G_{n+2}(T\mathcal R)\ge c$ on $N=1$.

Fix $|z|\le1/2$ and let $\chi_L(w)=\chi(|w-1|/L)$, $L\ge2$, with
$\chi$ as in the proof of Lemma~\ref{transfer}. Since the normal
derivative of $\chi_L$ vanishes on $q=1$, Green's formula gives
\begin{align*}
 \int_{q>1}\chi_L\Delta_w\phi\dd q\dd r
 &=\int_{q>1}(\phi+\tfrac n2\log L)\Delta_w\chi_L\dd q\dd r
      +\int_{\R}\chi_L(1+ir)(-\phi_q)(z,1+ir)\dd r\\
 &\ge -C+c\int_{-L}^L(1+r^2)^{-1/2}\dd r .
\end{align*}
Here $\int_{q>1}\Delta_w\chi_L=0$ and $|w|\asymp L$ on the support
of $\Delta_w\chi_L$, so the first term is bounded by \eqref{unif}.
Fix $L$ large enough that the last line exceeds one. On
$K=\{|z|\le1/2,\ q\ge1,\ |w-1|\le2L\}$ we have $s\ge3/4$ and
$T\ge c_L>0$. Integrating in $z$ and using \eqref{curv} and
$dP=\pi^2 s\dd z\dd q\dd r$ after angular integration, we obtain
$\int_K T\mathcal R\dd P\ge c_*>0$. The kernel is bounded below
by a positive constant for $N(P)=1$ and $P'\in K$. This proves
the claim. By \eqref{gain2}, $T\ge\K_j S+\delta T$ for some
$0<\delta<1$ independent of $j$. Thus \eqref{pair} holds with
$\lambda=(1-\delta)^{-1}$.

We now estimate $m_0$. Differentiating \eqref{map}, we have
\[
 m_0=\tfrac14\mathfrak c_n n^2\int_{\HH^n}|b|^2 |d_\eta|^{-n-2} u(\eta)^p\dd\eta .
\]
By \eqref{upper} and scaling, it suffices to prove $m_0\le C/s$ for
$N=1$. For $\rho(\eta)$ small, $|d_\eta|\ge c$, and for $\rho(\eta)$
large, $|d_\eta|\ge c\rho(\eta)^2$. Both integrals are bounded since
$u^p\le C\rho^{-\alpha p}$ and $\alpha p<Q$. On the remaining annulus
$|b|^2u(\eta)^p\le C$ and $|d_\eta|\ge c(s+\rho(\eta^{-1}\circ(z,t))^2)$.
Thus this part is bounded by
$C\int_0^\infty r^{Q-1}(s+r^2)^{-n-2}\dd r=C'/s$.
Consequently $m_0\le CZ_0$.

By Young's inequality, $A_j^{p-1} Z_0\le aZ_0^{2-1/p}+C_a A_j^{2p-1}$.
Taking $a=2/(p^2 C_0)$ and using \eqref{Z}, we obtain
$\K_j Z_0\le Z_0/2+C_a\K_j S_j$. Fix $\eps>0$ so small that
$k=\max\{1/2,(1+C_a\eps)/\lambda\}<1$. By \eqref{pair},
\[
 \K_j(S_j+\eps Z_0)\le (1+C_a\eps)\K_j S_j+\tfrac{\eps}2Z_0
 \le k(S_{j+1}+\eps Z_0).
\]
Since $m_0\le (C/\eps)(S_0+\eps Z_0)$, applying \eqref{direct}
successively gives $m_j\le C_\eps k^j(S_j+\eps Z_0)$.
As $s\le N^2$, we have $S_j\le CN^{-\alpha p}\le CZ_0$. Hence
\[
 |\nabla_z S_j|^2\le4p^2 A_j^{2p-1}m_j
       \le C_\eps k^j N^{-2\alpha p}/s.
\]
Let $|z_0|^2=|z_1|^2=q$ and $z_0\ne z_1$. For
$z_\tau=(1-\tau)z_0+\tau z_1$, we have
$q-|z_\tau|^2=\tau(1-\tau)|z_1-z_0|^2$.
Since $S_j=u^p$ at both endpoints, we obtain
\[
 |u(z_1,t)^p-u(z_0,t)^p|
 \le |z_1-z_0|\int_0^1|\nabla_z S_j(z_\tau,w)|\dd\tau
 \le C_\eps |w|^{-\alpha p/2} k^{j/2}\int_0^1\frac{\dd\tau}{\sqrt{\tau(1-\tau)}}.
\]
Since the last integral equals $\pi$, letting $j\to\infty$ gives $u(z_1,t)=u(z_0,t)$.
\end{proof}

By Proposition~\ref{main}, we may write $u(z,t)=U(s,t)$, where
$s=|z|^2$ as in \eqref{eq:coord}. Equation \eqref{pde} reduces to
\[
 -4s(U_{ss}+U_{tt})-4nU_s=U^p.
\]
By the even Taylor expansion in $|z|$, $U$ is smooth up to $s=0$
away from the origin. We now use the method of moving planes in
an auxiliary Euclidean space to prove evenness in $t$ and strict
monotonicity for $t>0$.

\begin{lemma}\label{lem:subcentral}
Let $\ps<p\le\pc$, and let $u=U(s,t)$ be a positive solution
on the punctured group that is radially symmetric in $z$.
Assume that the origin is a nonremovable singularity
and that $u\le C\rho^{-\alpha}$. Then $U(s,t)=U(s,-t)$ and
$U_t(s,t)<0$ for $s,t>0$.
\end{lemma}
\begin{proof}
Let $X=(y,t)\in\R^{n+1}\times\R$ and $s=|y|$. Then
\[
 -\Delta U=\frac{U^p}{4|y|}\qquad\text{in }\R^{n+2}\setminus\{0\}.
\]
Indeed, $U_s$ is bounded on compact sets away from the origin, so
the boundary integral over $|y|=\epsilon$ tends to zero as
$\epsilon\downarrow0$. Thus the equation holds weakly across the axis.
Fix $q>0$ and consider the Kelvin transform
\[
 K(X)=|X|^{-n}U\left(\frac{|y|}{|X|^2},q+\frac{t}{|X|^2}\right)
\]
Then $-\Delta K=K^p/(4|y|\,|X|^\sigma)$ away from $0$ and
$(0,-1/q)$, where $\sigma=n+2-np\in[0,1)$. The second singularity
is nonremovable and $K(X)=O(|X|^{-n})$ as $|X|\to\infty$.

For $\lambda>0$, let $D_\lambda=\{t>\lambda\}$, $X^\lambda=(y,2\lambda-t)$
and $K^\lambda(X)=K(X^\lambda)$. Since $|X^\lambda|<|X|$ in
$D_\lambda$, testing the difference of the two equations by
$w=(K-K^\lambda)_+$, we obtain
\[
 \int_{D_\lambda}|\nabla w|^2\le\int_{D_\lambda}Vw^2,\qquad
 V=\frac{pK^{p-1}}{4|y|\,|X|^\sigma}.
\]
Here $V\in L^{(n+2)/2}(D_\lambda)$ since $(n+2)/2<n+1$ and
$V=O(|y|^{-1}|X|^{-2})$ at infinity. To justify the test, we first
cut off near the two reflected singularities and at infinity. Since
$0\le w\le K$, the error $\int w^2|\nabla\chi|^2$ tends to zero.
Fatou's lemma applied to the estimate for $\chi w$ gives the above
inequality.

By H\"older's inequality and the Sobolev inequality,
\[
 \int_{D_\lambda}|\nabla w|^2
 \le C\|V\|_{L^{(n+2)/2}(\{w>0\})}\int_{D_\lambda}|\nabla w|^2 .
\]
Thus $K\le K^\lambda$ in $D_\lambda$ for $\lambda$ sufficiently large.
Suppose the plane stops at $\lambda_0>0$. By the strong minimum
principle, $K^{\lambda_0}-K>0$ off the axis. Equality is impossible
since $K^{\lambda_0}$ has a nonremovable singularity at
$(0,2\lambda_0+1/q)$, whereas $K$ is bounded near this point.
By dominated convergence on $D_{\lambda_0/2}$,
$\|V\|_{L^{(n+2)/2}(\{w>0\})}\to0$ as $\lambda\uparrow\lambda_0$.
Hence the plane can be moved further, a contradiction.

Inverting the inequality at $\lambda=0$, we obtain
$U(s,q+\tau)\le U(s,q-\tau)$ for $s,\tau>0$. Letting $q\downarrow0$
and repeating the argument with $t$ replaced by $-t$ gives evenness.
Varying $q>0$ gives $U_t\le0$ for $s,t>0$. Since $U$ decays at
infinity, the strong minimum principle applied to $-U_t$ yields
$U_t<0$ there.
\end{proof}

\subsection{The unique positive homogeneous solution}\label{subsec:homogeneous}

We use the notation in \eqref{eq:coord} and \eqref{eq:angular-intro}.
For $\ps<p\le\pc$, we have $n/2\le b<n$.
Writing $U=R^{-b}W(x,\theta)$
in the equation for $U$, we obtain
\begin{equation}\label{eq:subcyl}
 a W_{xx}+(n-2b)a W_x+(a W_\theta)_\theta-b(n-b) aW+dW^p=0 .
\end{equation}
Since $U$ is smooth up to $s=0$ away from the origin, $W$ is
smooth in $\theta$ up to both endpoints.

We use the strict monotonicity in $t$ to determine the second
eigenvalue of the linearized operator and prove uniqueness.

\begin{lemma}\label{lem:homogeneous}
Equation \eqref{eq:angular-intro} has a unique positive regular
solution $\Phi_p$. The solution is symmetric about $\pi/2$ and satisfies
\[
 \Phi_p'(0)=-\Phi_p(0)^p/(4n),\qquad
 \Phi_p'(\pi)=\Phi_p(\pi)^p/(4n).
\]
The first eigenvalue of the angular linearization $L_{\Phi_p}$ is
simple and negative. The second eigenvalue is $2b+1-n>0$.
\end{lemma}

\begin{proof}
We first prove existence. Let $H$ be the subspace of
$H^1(\Sph^{n+1})$ consisting of functions depending only on
the polar angle $\theta$. Consider
\[
 \inf\left\{ A(v,v)=\int_0^\pi a\big((v')^2+b(n-b) v^2\big)\dd\theta
 : v\in H,\quad \int_0^\pi d(v_+)^{p+1}\dd\theta=1\right\}.
\]
The embedding of $H$ into $L^{p+1}(d\dd\theta)$ is compact.
Indeed $1/\sin\theta\in L^r(\Sph^{n+1})$ for $r<n+1$. If $n>1$,
since $p+1<2n/(n-1)$, we can choose $r$ close to $n+1$ such that
$(p+1)r/(r-1)<2(n+1)/(n-1)$. The assertion follows from H\"older's
inequality and the Rellich theorem. For $n=1$ we take any $1<r<2$.
Thus the infimum $m$ is attained by some $v\ge0$. Then
$\Phi=m^{1/(p-1)}v$ solves \eqref{eq:angular-intro} weakly and is positive
in $(0,\pi)$ by uniqueness for the initial value problem.

We verify regularity at zero. Since $(a\Phi')'$ is integrable,
$a\Phi'$ has a limit there, which must be zero by finite energy. Hence
\begin{equation}\label{eq:subpole}
 a(\theta)\Phi'(\theta)=\int_0^\theta(b(n-b) a\Phi-d\Phi^p)\dd r ,
\end{equation}
where the integrand is evaluated at $r$. By the Cauchy--Schwarz
inequality, $\Phi=O(\theta^{-\gamma})$ for any $\gamma>(n-1)/2$.
Choose $\gamma<\min\{b,n/p\}$. It follows from \eqref{eq:subpole}
that $\Phi'=O(\theta^{-p\gamma})$. If $p\gamma>1$, integration
improves the exponent $\gamma$ to $p\gamma-1$. Since the successive
exponents are $b+p^j(\gamma-b)$, after finitely many steps we obtain
$p\gamma\le1$. In the case of equality the logarithmic bound allows
us to take any sufficiently small positive exponent. Thus $\Phi$
and then $\Phi'$ are bounded.

If $\Phi(0)=0$, \eqref{eq:subpole} gives
$\sup_{[0,h]}|\Phi'|\le C\sup_{[0,h]}\Phi$, which implies $\Phi=0$
on $[0,h]$ for small $h$, a contradiction. Substituting $r=\theta t$
in \eqref{eq:subpole} gives the asserted derivative and, by induction,
smoothness at zero. The proof at $\pi$ is the same.

Let $\Phi$ be any positive regular solution of \eqref{eq:angular-intro}.
Then $U=R^{-b}\Phi$ satisfies the assumptions of
Lemma~\ref{lem:subcentral}. Consequently $\Phi(\pi-\theta)=\Phi(\theta)$
and
\[
 -U_t=R^{-b-1}h,\qquad
 h=\sin\theta\,\Phi'+b\cos\theta\,\Phi>0\quad(0<\theta<\pi/2).
\]
Since $-U_t$ solves the linearized equation, we have
\[
 L_\Phi h=\nu h,\qquad L_\Phi v=-a^{-1}(av')'+b(n-b) v-p(d/a)\Phi^{p-1}v,
\]
where $\nu=b(n-b)-(b+1)(n-b-1)=2b+1-n>0$.
Since $h$ is odd about $\pi/2$, we have $h(\pi/2)=0$
and $h<0$ in $(\pi/2,\pi)$.

We claim that $\nu$ is the second eigenvalue of $L_\Phi$.
Let $\mathcal Q$ be the quadratic form of $L_\Phi$ on $H$.
By the compact embedding proved above, $L_\Phi$ has discrete
spectrum and the minimum of $\mathcal Q(v,v)$ under
$\int_0^\pi av^2\dd\theta=1$ is attained. The same holds on
each half interval with $v(\pi/2)=0$.
On $(0,\pi/2)$, let $\psi\ge0$ be a first eigenfunction for this
problem and $\mu$ its eigenvalue. Multiplying the equations for $h$
and $\psi$ by $a\psi$ and $ah$, respectively, and integrating, we have
$(\nu-\mu)\int_0^{\pi/2}ah\psi\dd\theta=0$. Since $h>0$ there,
$\mu=\nu$. Using $-h$ on $(\pi/2,\pi)$, we obtain the same result.
Adding the two inequalities obtained above gives, for $v\in H$ with $v(\pi/2)=0$,
\begin{equation}\label{eq:subindex}
 \mathcal Q(v,v)\ge\nu\int_0^\pi av^2\dd\theta .
\end{equation}
Since $\mathcal Q(\Phi,\Phi)=(1-p)A(\Phi,\Phi)<0$, the first
eigenvalue is negative. A nonzero linear combination of the first two
eigenfunctions can be chosen to vanish at $\pi/2$. Applying
\eqref{eq:subindex} to it gives $\lambda_2(L_\Phi)\ge\nu$.
Thus $\lambda_2(L_\Phi)=\nu$ and the first eigenvalue is simple.
A first eigenfunction can be chosen positive by the strong maximum
principle. Its regularity and positivity at the poles follow as in
\eqref{eq:subpole}.

Finally, let $\Phi_1,\Phi_2$ be two such solutions. We may assume
$\Phi_1(\pi/2)\le\Phi_2(\pi/2)$. Applying \eqref{eq:subindex} for
$\Phi_1$ to $v=(\Phi_1-\Phi_2)_+$ and using convexity, we get
\[
 \nu\int_0^\pi av^2\dd\theta
 \le\int_0^\pi d\big(\Phi_1^p-\Phi_2^p-p\Phi_1^{p-1}v\big)v\dd\theta
 \le0 .
\]
Thus $\Phi_1\le\Phi_2$. Testing the equation for $\Phi_1$ by
$\Phi_2$ and conversely, we obtain
\[
 \int_0^\pi d\Phi_1\Phi_2(\Phi_2^{p-1}-\Phi_1^{p-1})\dd\theta=0.
\]
It follows that $\Phi_1=\Phi_2$. This completes the proof.
\end{proof}

\subsection{Asymptotics and existence of subcritical singular solutions}
\label{subsec:subends}

We first determine the asymptotic behavior of subcritical singular
solutions at the origin and at infinity. We then construct a solution
with fast decay at infinity.
The following annular estimates also apply at the critical exponent.
They require no lower bound at infinity.

\begin{lemma}\label{lem:annular}
Let $\ps<p\le\pc$ and let $u$ be a positive solution of \eqref{pde}
satisfying \eqref{upper}. Fix $\xi_0$ with $\rho(\xi_0)=1$ and set
\[
 v_r(\xi)=\frac{u_r(\xi)}{u_r(\xi_0)} .
\]
For each $K\Subset\HH^n\setminus\{0\}$ and each integer $k\ge0$,
\[
 C_K^{-1}\le v_r\le C_K\quad\text{on }K,\qquad
 \|v_r\|_{C^k(K)}\le C_{K,k},
\]
with constants independent of $r>0$. Every sequence of rescaled
solutions $u_r$ has a subsequence converging locally smoothly
to zero or to a positive
solution of \eqref{pde}. The same conclusions hold as $r\downarrow0$
for solutions of \eqref{eq:equation} in a punctured ball satisfying
$u=O(\rho^{-\alpha})$ near zero.
\end{lemma}

\begin{proof}
The rescaled solutions $u_r$ are uniformly bounded on each compact annulus
by \eqref{upper}. Applying Harnack's inequality to
$-\Lap u_r=u_r^{p-1}u_r$ on an annulus containing $K$ and $\xi_0$
gives the two-sided bounds for $v_r$. Since
$-\Lap v_r=u_r(\xi_0)^{p-1}v_r^p$ and $u_r(\xi_0)$ is bounded, the interior
estimates \cite{CDG,F75,FS} give the asserted $C^k$ bounds.
Passing to a subsequence, we may assume that $u_r(\xi_0)$ converges and
that $v_r$ converges locally smoothly to a positive function.
The conclusion follows from $u_r=u_r(\xi_0)v_r$. For a punctured ball,
each fixed compact annulus lies in the rescaled domain for all
sufficiently small $r$, so the same argument applies.
\end{proof}

For the rest of this subsection let $\ps<p<\pc$. By
Proposition~\ref{main}, every global singular solution has the form
$u=\rho^{-\alpha}W(x,\theta)$ in the coordinates \eqref{eq:coord}.

\begin{lemma}\label{lem:subends}
Let $u$ be a positive solution of \eqref{pde} with a nonremovable
singularity at the origin. Then $W(x,\cdot)\to\Phi_p$ as
$x\to-\infty$. Either $u=U_p$ or $W(x,\cdot)\to0$ as
$x\to+\infty$. The convergence is uniform on $[0,\pi]$.
\end{lemma}

\begin{proof}
Define
\[
 E(x)=\frac12\int_0^\pi a(W_x^2-W_\theta^2-b(n-b) W^2)\dd\theta
            +\frac1{p+1}\int_0^\pi dW^{p+1}\dd\theta .
\]
Multiplying \eqref{eq:subcyl} by $W_x$ and integrating by parts, we obtain
\begin{equation}\label{eq:subenergy}
 E'(x)=(2b-n)\int_0^\pi aW_x^2\dd\theta\ge0 .
\end{equation}
Here the boundary terms vanish since $a(0)=a(\pi)=0$.

By Lemmas~\ref{lem:subcritical} and~\ref{lem:annular}, every sequence
of rescaled solutions $u_r$ has a subsequence converging in
$C^\infty_{\rm loc}(\HH^n\setminus\{0\})$. By radial symmetry in $z$
and the even Taylor expansion in $|z|$, the corresponding translates
of $W$ converge smoothly up to both poles along this subsequence.
In particular, $E$ is bounded. By \eqref{eq:subenergy},
$\int_{\R\times(0,\pi)}aW_x^2\dd x\dd\theta<\infty$.
Thus every limit of $W(x+x_j,\theta)$ as $x_j\to\pm\infty$
is independent of $x$.
By Lemma~\ref{lem:homogeneous}, the only possibilities are zero and
$\Phi_p$. Their energies are $0$ and
$-(p-1)A(\Phi_p,\Phi_p)/(2(p+1))<0$, respectively. Since $E$ is
monotone, the limit at each end is unique. By nonremovability
and \cite[Theorem~1.2(3)]{XY}, the limit at $-\infty$ is $\Phi_p$.
If the same holds at $+\infty$, then $E$ is constant. It follows
from \eqref{eq:subenergy} that $u=U_p$. This is the case in
particular if $u$ satisfies a global two-sided bound.
\end{proof}

We next determine the leading term at infinity when the limit
of $W$ is zero.

\begin{proposition}\label{pr:fastdecay}
Let $u$ be a positive solution of \eqref{pde} with a nonremovable
singularity at the origin. If $u\not\equiv U_p$, then
$u^p\in L^1(\HH^n)$ and
\begin{equation}\label{eq:fastdecay}
             \lim_{\rho(\xi)\to\infty}\frac{u(\xi)}{\Gamma(\xi)}
                   =\int_{\HH^n}u^p\dd\eta\in(0,\infty).
\end{equation}
\end{proposition}

\begin{proof}
We first prove that $u^p\in L^1(\HH^n)$. Let
$w(x)=\int_0^\pi aW(x,\theta)\dd\theta$.
Integrating \eqref{eq:subcyl} in $\theta$ and using
$aW_\theta=0$ at $0$ and $\pi$, we obtain
\[
 \mathcal Lw:=w''-(2b-n)w'-[b(n-b)-h(x)]w=0,\qquad
 h(x)=\frac1{w(x)}\int_0^\pi dW^p\dd\theta .
\]
By Lemmas~\ref{lem:annular} and~\ref{lem:subends},
$\max_\theta W(x,\theta)\le Cw(x)\to0$ as $x\to\infty$.
Hence $h(x)\le Cw(x)^{p-1}\to0$.

Choose $(n+1)/p<\nu<n$. Since $bp=b+1<n+1$, we have $\nu>b$.
Take $x_0$ so large that $h<\min\{b(n-b),\nu(n-\nu)\}$ for $x\ge x_0$.
Let $v(x)=w(x_0)e^{-(\nu-b)(x-x_0)}$. Then
$\mathcal Lv=[h-\nu(n-\nu)]v<0$. Since $w-v$ vanishes at $x_0$
and tends to zero at infinity, the maximum principle gives $w\le v$.
Thus $u=e^{-bx}W\le Ce^{-\nu x}=C\rho^{-2\nu}$ for $x\ge x_0$,
where $2p\nu>Q$. This proves the assertion at infinity.
Near zero it follows from \eqref{upper} and $\alpha p<Q$.

We now use the integral representation in Lemma~\ref{lem:representation}.
Let $r=\rho(\xi)\to\infty$. On $\rho(\eta)<r/2$ the ratio
$\Gamma(\eta^{-1}\circ\xi)/\Gamma(\xi)$ is bounded and tends to one
locally uniformly in $\eta$. On the remaining region, by scaling,
\[
 \int_{\rho(\eta)\ge r/2}\Gamma(\eta^{-1}\circ\xi)u(\eta)^p\dd\eta
 \le Cr^{2-2p\nu}=o(r^{2-Q}).
\]
Dominated convergence on the first region and the estimate on the
second give \eqref{eq:fastdecay}.
\end{proof}

\phantomsection\label{subsec:fast}
To construct a solution with fast decay, we apply the Kelvin
transform to the equation in $\R^{n+2}$ from Lemma~\ref{lem:subcentral}.
Write $X=(Y,t)\in\R^{n+1}\times\R$. With $\sigma=n+2-np\in(0,1)$, set
\[
 K(X)=\frac{1}{4|Y|\,|X|^\sigma}.
\]
Fix $(n+2)/2<r<\min\{n+1,(n+2)/(1+\sigma)\}$. Writing $R=|X|$ and
$|Y|=R\sin\theta$, we have
\[
 \int_{B_1}K^r\dd X
 =\frac{|\Sph^n|}{4^r}\int_0^1 R^{n+1-(1+\sigma)r}\dd R
 \int_0^\pi(\sin\theta)^{n-r}\dd\theta<\infty.
\]
Thus $K\in L^r_{\rm loc}(\R^{n+2})$ by homogeneity.

\begin{lemma}\label{lem:inverted}
There exists a function $V\in W^{2,r}_{\rm loc}(\R^{n+2})$, invariant
under rotations of $Y$, satisfying
\begin{equation}\label{eq:inverted}
 -\Delta V=K V^p\quad\text{in }\R^{n+2},\qquad
 0<V\le V(0)=1.
\end{equation}
\end{lemma}

\begin{proof}
Let $\Omega$ be the unit ball in $\R^{n+2}$. For $\tau\ge0$ and
$V\in C(\overline\Omega)$ invariant under rotations of $Y$,
let $\mathcal T_\tau(V)$ be the solution $w$ of
\[
 -\Delta w=KV_+^p\quad\text{in }\Omega,\qquad w=\tau\quad\text{on }\partial\Omega.
\]
By the $W^{2,r}$ estimate and the compact embedding into $C^0$,
$\mathcal T_\tau$ is compact. Every fixed point is at least $\tau$.

We claim that $\mathcal T_0$ has only the zero fixed point.
Suppose otherwise. Extend a nonzero fixed point $V$ by zero and
put $V_\ell(X)=V(\ell X)$ for $\ell>1$. Since
$I=\int_\Omega|\nabla V|^2=\int_\Omega KV^{p+1}>0$, we have
\[
 \int_\Omega KV^p V_\ell
   =\int_\Omega\nabla V\cdot\nabla V_\ell
   \le \ell^{-n/2} I .
\]
Since $V\in W^{2,r}(\Omega)$ vanishes on $\partial\Omega$, its zero
extension belongs to $W^{1,r/(r-1)}(\R^{n+2})$. Thus we can
differentiate the left hand side at $\ell=1$ from the right by
approximation. Since equality holds at $\ell=1$ and
$\int K V_\ell^{p+1}=\ell^{-(n+1-\sigma)}I$, we obtain
\[
 -\frac{n+1-\sigma}{p+1}I
 =\int_\Omega KV^p X\cdot\nabla V\le-\frac n2 I .
\]
This contradicts $n(p+1)/2=n+1-\sigma/2$.

Fix $M>1$. By rescaling $V$, $h\mathcal T_0$ has no nonzero fixed
point for $0\le h\le1$. Thus the Leray--Schauder degree of
$\mathrm{Id}-\mathcal T_0$ in $\{\|V\|_\infty<M\}$ is one, whereas
that of $\mathrm{Id}-\mathcal T_{M+1}$ is zero. By homotopy invariance
\cite{Deimling}, for some $\tau\in(0,M]$ there is a fixed point $V_M$
of $\mathcal T_\tau$ with $\|V_M\|_\infty=M$.

We show that $V_M(0)=M$. For $0<\mu<1$, reflect
$\Omega_\mu=\Omega\cap\{X_i>\mu\}$ across $X_i=\mu$. Since the
reflection decreases $|X|$ and does not increase $|Y|$, we have
$K^\mu\ge K$ a.e. Moreover, $D=(V_M-V_M^\mu)_+\in H^1_0(\Omega_\mu)$
since $\tau$ is the minimum of $V_M$. As in the proof of
Lemma~\ref{lem:subcentral}, we obtain
\[
 \int|\nabla D|^2\le p M^{p-1}\int KD^2
 \le C M^{p-1}\|K\|_{L^{(n+2)/2}(\{D>0\})}\int|\nabla D|^2 .
\]
Thus $D=0$ for $\mu$ close to one. If the plane stops at a positive
value, the strong minimum principle gives $V_M^\mu>V_M$ in $\Omega_\mu$,
since the reflected spherical boundary lies in $\Omega$, where
$V_M>\tau$. The same dominated convergence argument then allows us
to move the plane further. Repeating the argument in both directions
of each coordinate proves $V_M(0)=M$.

Set $\ell_M=M^{-(p-1)/(1-\sigma)}$. By the homogeneity of $K$,
\[
 \widetilde V_M(X)=M^{-1}V_M(\ell_M X)
\]
solves \eqref{eq:inverted} in the ball of radius $\ell_M^{-1}$.
Letting $M\to\infty$ and using the interior $W^{2,r}$ estimates,
we obtain a subsequence converging locally uniformly to a solution
$V$ of \eqref{eq:inverted}. Since $V(0)=1$, $V>0$ by the strong
minimum principle.
\end{proof}

\begin{proposition}\label{pr:fastexistence}
For each $M>0$ there exists a positive solution $u$ of \eqref{pde}
with a nonremovable singularity at the origin satisfying
\eqref{eq:fastdecay} and $\int_{\HH^n}u^p\dd\xi=M$.
\end{proposition}

\begin{proof}
Choose $V$ as in Lemma~\ref{lem:inverted}.
By the Kelvin transform and $-n-4+2+\sigma+np=0$,
\[
 \widetilde U(X)=|X|^{-n}V(X/|X|^2)=U(|Y|,t),\qquad
 -\Delta\widetilde U=\frac{\widetilde U^p}{4|Y|}
 \quad\text{in }\R^{n+2}\setminus\{0\}.
\]
This holds weakly across the axis away from zero by local $W^{2,r}$
regularity. We verify that $u(z,t)=U(|z|^2,t)$ solves \eqref{pde}.
By averaging over $U(n)$, it suffices to consider test functions
$\psi(s,t)$. Using the Lipschitz test function $\psi(|Y|,t)$ in the
Euclidean equation by approximation, we have
\[
 4\int s^n(U_s\psi_s+U_t\psi_t)\dd s\dd t
 =\int s^{n-1}U^p\psi\dd s\dd t .
\]
Up to a common constant this is the weak formulation of \eqref{pde}.
The same change of variables gives local square integrability of
$\nabla_Hu$ off zero. By positivity and interior regularity
\cite{F75,FS}, $u$ is smooth there.

Since $V(0)=1$, $\rho^{Q-2}u\to1$ at infinity. If the origin were
removable, this would contradict \cite[Theorem~1.1]{MO}.
By \cite[Theorem~1.2]{XY}, \eqref{upper} holds near zero and hence
on the punctured group. Since $\alpha<Q-2$, we have $u\not\equiv U_p$.
Proposition~\ref{pr:fastdecay} now gives \eqref{eq:fastdecay}.
For $\ell>0$, we have
$\int_{\HH^n}u_\ell^p\dd\xi=\ell^{\alpha+2-Q}\int_{\HH^n}u^p\dd\xi$,
and since $\alpha+2-Q<0$, we can choose $\ell$ so that
$\int_{\HH^n}u_\ell^p\dd\xi=M$.
\end{proof}

\subsection{A uniqueness principle for critical solutions}\label{sec:dglobal}

Let $p=\pc$, so that $b=n/2$. By Proposition~\ref{main} and
\cite[Corollary~1.1]{XY}, every global singular solution is radially
symmetric in $z$ and satisfies
\begin{equation}\label{eq:dglobal}
 -\Lap u=u^p\quad\text{in }\HH^n\setminus\{0\},\qquad
 0<c_u\le \rho^n u\le C_u<\infty .
\end{equation}
Write $u=\rho^{-n}W(x,\theta)$ as in \eqref{eq:coord}. Following
Wei and Yang \cite[Sections~5--6]{WY}, we project $W$ onto the first
eigenfunction of an angular operator. We show that the value and
derivative of this projection at $x=0$ determine $W$.

We first bound $W(x,\cdot)$ by $W_B(0,\cdot)$, where $W_B$ is the Jerison--Lee solution
\begin{equation}\label{eq:bub}
 W_B(x,\theta)=(2n)^n[2(\cosh x+\sin\theta)]^{-b}.
\end{equation}

\begin{lemma}\label{lem:critical-gradient}
Let $u(z,t)=U(s,t)$ satisfy \eqref{eq:dglobal}. Set
$V=s^bU=(\sin\theta)^b W$ and $g=s^{-2}(ds^2+dt^2)$. Then for $s>0$,
\begin{equation}\label{eq:G}
 G=n^2-4|\nabla_g\log V|^2-V^{p-1}>0 .
\end{equation}
Moreover, $G=O(\sin^2\theta)$ uniformly in $x$ at both poles.
\end{lemma}

\begin{proof}
The equation for $V$ is $-4\Delta_gV+n(n-2)V=V^p$.
Let $\chi=V^{-1/b}$, $\psi=\chi-1/(2n^2)$ and
$P_0=|\nabla_g\chi|^2-\chi^2+\chi/n^2$. Then
$G=-n^2P_0/\chi^2$ and $\Delta_g\chi=2\psi+(b+1)P_0/\chi$.
Writing $S=\nabla_g^2\chi-\psi g$, we obtain by the Bochner formula
\[
 \Delta_g P_0=2|S|^2+2\psi\operatorname{tr}_g S+
 2(b+1)\langle\nabla_g(P_0/\chi),\nabla_g\chi\rangle_g .
\]
Since $2|S|^2\ge(\operatorname{tr}_g S)^2$ and
$\operatorname{tr}_g S=(b+1)P_0/\chi$,
\[
 \Delta_g P_0-2(b+1)\langle\nabla_g\log\chi,\nabla_gP_0\rangle_g
 \ge \frac{(b+1)P_0}{\chi^2}\big((b-1)P_0+\chi/n^2\big).
\]
We first show that $P_0\le0$. Since $4nU_s(0,t)=-U(0,t)^p$,
we have $\chi=U(0,t)^{-1/b}/s+1/(2n^2)+O(s)$ on fixed annuli near
$s=0$. Differentiating this expansion gives $P_0=O(1)$.
By Lemma~\ref{lem:annular}, this bound is uniform under translations
in $x$. Since $\chi\asymp(\sin\theta)^{-1}$ by \eqref{eq:dglobal},
we obtain $G=O(\sin^2\theta)$ and $P_0/\sqrt\chi\to0$ uniformly
at both poles.

Suppose that $\sup P_0/\sqrt\chi>0$. Translating a maximizing
sequence in $x$ to zero and passing to a subsequence, we obtain a
solution satisfying \eqref{eq:dglobal} for which this supremum is
attained at an interior point. At this point
$\nabla_g P_0=P_0\nabla_g\chi/(2\chi)$ and
$\Delta_g P_0\le P_0\Delta_g\chi/(2\chi)
-P_0|\nabla_g\chi|^2/(4\chi^2)$. Substitution gives
\[
 0\ge (b^2+b/2-1/4)P_0+(b+1/4)\chi^2+\chi/(4n^2),
\]
a contradiction since $b\ge1/2$. If $P_0$ vanishes at an interior
point, the strong maximum principle gives $P_0\equiv0$, and hence
$S=0$ by the Bochner formula. On the geodesic $(s,t)=(e^x,0)$,
$\psi$ is bounded by \eqref{eq:dglobal} and satisfies $\psi''=\psi$.
Thus $\chi=1/(2n^2)$ there, contradicting $P_0=0$. This proves \eqref{eq:G}.
\end{proof}

We now write $W$ and $W_B$ as functions of $x$ and
$y=\pi/2-\theta$. Set $I=(0,\pi/2)$ and $c=\cos y$.

\begin{lemma}\label{lem:ang}
Every solution of \eqref{eq:dglobal} that is radially symmetric
in $z$ satisfies, for $0<y<\pi/2$,
\begin{equation}\label{eq:press}
 W(x,y)<W_B(0,y),\qquad 0<\partial_y\log W(x,y)<b\tan(y/2).
\end{equation}
The inequality $W(x,y)<W_B(0,y)$ also holds at $y=0$ and $y=\pi/2$.
\end{lemma}
\begin{proof}
In $(x,y)$ coordinates, $g=c^{-2}(dx^2+dy^2)$. We use Euclidean
derivatives unless otherwise indicated. Let
\[
 S=8b^2 W^{-1/b},\qquad F=S-c .
\]
By Lemma~\ref{lem:critical-gradient},
$G/n^2=1-2c/S-|\nabla_g\log V|^2/b^2>0$.
Since $F/c=8b^2V^{-1/b}-1$, we have
$S^2G/(n^2c^2)=F^2-1-|\nabla F|^2-2F\tan y\,F_y$.
Set $\mathcal D=\partial_{xx}+\partial_{yy}-2b\tan y\,\partial_y$.
By \eqref{eq:subcyl},
$\mathcal D S=-bS+2b/c+(b+1)|\nabla S|^2/S$.

We claim that $h=F_y=S_y+\sin y>0$ in $I$. Let
\[
 D_S=\mathcal D+b-2(b+1)\nabla\log S\cdot\nabla
                       +(b+1)|\nabla\log S|^2 .
\]
Differentiating the equation for $S$ and using
$G/n^2=c^2(1-|\nabla\log S|^2)-2c(1+S_y\sin y)/S$, we obtain
\[
 D_S S_y=2bh/c^2,\qquad
 D_S(\sin y)=-(b+1)\left(\frac{G\sin y}{n^2c^2}+\frac{2h}{cS}\right).
\]
Adding these identities and substituting $h=cH_1$, we obtain
\begin{equation}\label{eq:angH}
 -\operatorname{div}(V^{2p}\nabla H_1)
   +(b+1)\frac{G}{n^2c^2}V^{2p} H_1
 =(b+1)\frac{G\sin y}{n^2c^3}V^{2p}.
\end{equation}
Here we have used $\nabla\log V^{2p}=-2(b+1)(\nabla\log S+(0,\tan y))$
to write the equation in divergence form.

By Lemma~\ref{lem:subcentral}, $h=0$ at $y=0$. At the pole,
$W_c=-W^p/(4n)$ gives $S_c=1$. Thus $h=O(c)$, and $H_1$ and
its first derivatives are uniformly bounded by the annular estimates.
Since $G=O(c^2)$ and $V^{2p}=O(c^{2b+2})$, the
right-hand side of \eqref{eq:angH} is integrable near the pole on
bounded strips and the boundary flux vanishes. Testing with
$-\chi_L^2 H_1^-$, where $\chi_L$ equals one on $[-L,L]$,
vanishes outside $[-2L,2L]$ and satisfies $|\chi_L'|\le C/L$, we obtain
\[
 \int V^{2p}\left(|\nabla(\chi_L H_1^-)|^2+
 (b+1)\frac{G}{n^2c^2}(\chi_L H_1^-)^2\right)
 \le \int V^{2p}|\chi_L'|^2(H_1^-)^2=O(L^{-1}).
\]
Letting $L\to\infty$, we obtain $H_1\ge0$. Since the right hand
side of \eqref{eq:angH} is strictly positive in $I$, we have $h>0$
there. Moreover, $G(x,0)>0$ implies $S(x,0)>2$, which gives $F(x,0)>1$. Thus
$S=F+c>1+c$ on $\overline I$, which proves $W<W_B(0,y)$, and
\[
 \partial_y\log W=\frac{b(\sin y-h)}S
 <\frac{b\sin y}{1+\cos y}=b\tan(y/2)\qquad (0<y<\pi/2).
\]

It remains to show that $W_y>0$. Let
$\mathcal L=-\mathcal D+b^2-pW^{p-1}/(4c)$. Then
\[
 (\mathcal L+2b/c^2)W_y=\frac{W^p}{4c}\tan y>0,\qquad
 \frac{(\mathcal L+2b/c^2)W}{W}=\frac{2bF}{Sc^2}>0.
\]
Let $\eta=W_y^-$ and $\varphi=\chi_L\eta$. By symmetry, $\eta=0$
at $y=0$. Also, $\eta$ vanishes near the pole since $W_y=W^p/(4n)>0$
there. We multiply the first equality by $-\chi_L^2\eta$ and the
second by $\varphi^2$. Subtracting the second from the first and
integrating by parts with weight $c^n$, we obtain
\[
 \begin{aligned}
 &\int_{\R\times I}c^n\left[W^2|\nabla(\varphi/W)|^2+
       \frac{2bF}{Sc^2}\varphi^2\right]\\
 &\qquad=\int_{\R\times I}c^n|\chi_L'|^2\eta^2
    -\int_{\R\times I}c^n\frac{W^p}{4c}\tan y\,\chi_L^2\eta
 \le\frac{C}{L}.
 \end{aligned}
\]
Here we have used the boundedness of $W_y$ and the identities
\[
 \begin{aligned}
 -\nabla W_y\cdot\nabla(\chi_L^2\eta)
   &=|\nabla\varphi|^2-|\chi_L'|^2\eta^2,\\
 \nabla W\cdot\nabla(\varphi^2/W)
   &=|\nabla\varphi|^2-W^2|\nabla(\varphi/W)|^2.
 \end{aligned}
\]
Since $F>0$, letting $L\to\infty$ gives $W_y\ge0$.
The equation for $W_y$ then gives $W_y>0$ in $\R\times I$.
\end{proof}

To estimate the potential in the equation for $W_1-W_2$, we linearize
at $W_B$ and use the resulting potential at $x=0$,
\[
 B(y)=\frac{pW_B(0,y)^{p-1}}{4c}=\frac{2b(b+1)}{c(1+c)} .
\]

\begin{lemma}\label{lem:secant}
Let $W_1,W_2$ be as in Lemma~\ref{lem:ang}. Set
$W_\sigma=(1-\sigma)W_1+\sigma W_2$ and
\[
 P(x,y)=\frac{p}{4c}\int_0^1 W_\sigma^{p-1}\dd\sigma,\qquad
 \delta=B-P .
\]
The same notation covers the linearization when $W_1=W_2$.
Then
\begin{equation}\label{eq:delta}
 0<P\le B,\quad 0\le P_y\le B',\quad
 0\le\delta(x,y)-\delta(x,0)\le B(y)-B(0).
\end{equation}
\end{lemma}
\begin{proof}
By \eqref{eq:press}, $W_\sigma\le W_B(0,y)$ and
$0\le(W_\sigma)_y\le b\tan(y/2)W_\sigma$. Thus
$pW_\sigma^{p-1}/(4c)\le B$ and its logarithmic derivative lies
between zero and $\tan y+\tan(y/2)=B'/B$. Integrating first in
$\sigma$ and then in $y$ gives \eqref{eq:delta}.
\end{proof}

To apply \eqref{eq:delta}, we need spectral estimates for
\[
 A_B=-a^{-1}\partial_y(a\partial_y)+b^2-B(y),\qquad
 a=c^n,\qquad (f,g)_a=\int_I a fg\dd y .
\]
The form domain consists of the restrictions to $I$ of functions
in $H^1(\Sph^{n+1})$ that depend only on $y=\pi/2-\theta$
and are even in $y$.

\begin{lemma}\label{lem:gap}
The operator $A_B$ has compact resolvent. Its first eigenfunction $e$,
normalized by $(e,e)_a=1$, can be chosen positive and is smooth up
to the pole in the one-sided sense. Let $\lambda_1<\lambda_2$ be the
first two eigenvalues and set
\[
 \kappa=\frac{n+5}{4},\qquad
 \mathcal E=\int_I c^n e^2\big(B(y)-B(0)\big)\dd y .
\]
Then for every $n\ge1$,
\begin{equation}\label{eq:three}
 \lambda_1<-\kappa,\qquad \lambda_2>\kappa,\qquad
 \mathcal E<2\kappa .
\end{equation}
\end{lemma}

\begin{proof}
Since $B\le C/c$, the weighted compact embedding used in
Lemma~\ref{lem:homogeneous} makes $B$ a compact form perturbation.
Hence $A_B$ has compact resolvent. A first eigenfunction may be
replaced by its absolute value, which is positive in the interior by
the strong maximum principle. Positivity and one-sided smoothness
at the pole follow by the argument after \eqref{eq:subpole}.

Let $t=\tan(y/2)$, $s_0=t^2$, $w=(1-s_0)/(1+s_0)^2$ and
$d\mu=(1-t^2)^{n-1}\dd t$ on $(0,1)$. Denote by $Q_B$ the form
of $A_B$. For $\varphi(y)=(1+t^2)^{(n-1)/2}f(t)$, we have
\begin{align}
 \|\varphi\|_a^2&=2\int w f^2\dd\mu ,\notag\\
 2Q_B[\varphi]&=\int\big[(1-t^2)(f')^2+(-3n+w)f^2\big]\dd\mu .
 \label{eq:formB}
\end{align}
Indeed, integration by parts in the mixed term gives a boundary
factor $t(1-t^2)^n/(1+t^2)$ vanishing at both endpoints. The
identity follows by density. Set
$\mathcal G=-(1-t^2)\partial_t^2+2nt\partial_t$. Taking $f=1+3t^2$ gives
\[
 \frac{A_B\varphi}{\varphi}
 =\frac14+\frac{\mathcal G f-3nf}{4wf}
 =\frac14-\frac{3(n+2)(1+s_0)^2}{4(1+3s_0)}.
\]
Since $8/9\le (1+s_0)^2/(1+3s_0)\le1$, pairing with $e$ gives
\begin{equation}\label{eq:firstbound}
 -(3n+5)/4<\lambda_1<1/4-2(n+2)/3<-\kappa .
\end{equation}

For the second eigenvalue restrict to $\int f\dd\mu=0$ and write
$f=\gamma H+g$, where $H=t^2-1/(2n+1)$, $g\perp1,H$ in $L^2(d\mu)$.
The first two positive eigenvalues of $\mathcal G$ on the space of
even functions are $4n+2$ and $8n+12$. Indeed, orthogonalizing the
even monomials gives polynomial eigenfunctions since $\mathcal G$
is symmetric and the coefficient of $t^k$ in $\mathcal G t^k$
is $k(k+2n-1)$.
Completeness follows by density, and projection onto finite sums
gives the corresponding form inequalities.

It follows from \eqref{eq:formB} that $2(Q_B[\varphi]-\kappa\|\varphi\|_a^2)$
is bounded below by
\[
 -2\gamma^2\|H\|_\mu^2+
 A_1\|g\|_\mu^2+A_2\int(1-w)(\gamma H+g)^2\dd\mu ,
 \qquad A_1=4n+8,\quad A_2=n+4 .
\]
Minimizing pointwise in $g$, we have
\[
 A_1g^2+A_2(1-w)(\gamma H+g)^2
 \ge \frac{A_1A_2(1-w)}{A_1+A_2(1-w)}\gamma^2H^2
 \ge \frac{A_1A_2}{A_1+A_2}(1-w)\gamma^2H^2 .
\]
With respect to the probability measure proportional to $H^2\dd\mu$,
the mean of $s_0$ is $(10n+1)/((2n+1)(2n+5))$. For $n\ge2$ and
$\gamma\ne0$, the integral of the last expression exceeds
$2\gamma^2\|H\|_\mu^2$ since
$1-w\ge s_0$ and
\[
 A_1A_2(10n+1)-2(A_1+A_2)(2n+1)(2n+5)=28n^2+6n-88>0 .
\]
For $n=1$, use $1-w\ge s_0+\tfrac34s_0(1-s_0)$ and the first
two moments $11/21,3/7$ to obtain $(60/17)(25/42)>2$.
If $\gamma=0$, the term $A_1\|g\|_\mu^2$ suffices. The min--max
principle and compactness give $\lambda_2>\kappa$.

To estimate $\mathcal E$, let
$\varphi_+=(1+t^2)^{(n-1)/2}\exp(3s_0/(1+s_0))$. Then
\[
 4R_+(c)=4A_B\varphi_+/\varphi_+
       =-2-12c+9c^2-\frac{6nc}{1+c}.
\]
Since $R_+$ is strictly convex in $c$, \eqref{eq:firstbound}
implies that $R_+-\lambda_1$ changes sign exactly once, from
negative to positive as $y$ increases. The function
$c^n(e'\varphi_+-e\varphi_+')$ vanishes at both ends and its
derivative equals $c^n(R_+-\lambda_1)e\varphi_+$. Thus
$e/\varphi_+$ is decreasing. Since $B$ is increasing,
\[
 \left[\left(\frac{e(y)}{\varphi_+(y)}\right)^2-
       \left(\frac{e(z)}{\varphi_+(z)}\right)^2\right](B(y)-B(z))\le0
 \qquad(y,z\in I).
\]
Integrating against $\dd\nu(y)\dd\nu(z)$, where
$\dd\nu=c^n\varphi_+^2\dd y$, we see that the mean of $B-B(0)$
with respect to $c^n e^2\dd y$ is at most its mean with respect to
$\dd\nu$.

Let $P_*=(1+s_0)^2(1+4s_0+3s_0^2-2s_0^3)$.
The ratio $P_*/\exp(6s_0/(1+s_0))$ is increasing, since
\[
 (1+s_0)^2 P_*'-6P_*=(1+s_0)^2s_0^2(6+8s_0-10s_0^2)\ge0 ,
\]
where the prime is in $s_0$. Since $B=b(b+1)/w$, applying the
same comparison once more gives
\[
 \mathcal E\le b(b+1)\left(
       \frac{\int P_*\dd\mu}{\int wP_*\dd\mu}-1\right)
       <\frac{n+5}{2}.
\]
For the strict inequality use the normalized moments
$\mathbb E_\mu s_0^j=(2j-1)!!/\prod_{i=0}^{j-1}(2n+2i+1)$.
Indeed, multiplying $\mathbb E_\mu[(n^2+4n+10)wP_*-n(n+2)P_*]$
by $\prod_{i=0}^4(2n+2i+1)$ gives
\[
 4680n+2072n^2+1076n^3+960n^4+232n^5+16n^6>0 .
\]
This completes the proof.
\end{proof}

With $e$ as in Lemma~\ref{lem:gap}, set
\[
 q_W(x)=(W(x,\cdot),e)_a .
\]
Combining \eqref{eq:delta} and \eqref{eq:three}, we show that $q_W(0)$
and $q_W'(0)$ determine $W$. The linearized version will be used in
the continuation argument and in the proof of Theorem~\ref{thm:critical-local}.

\begin{proposition}\label{th:cone}
Let $W_1,W_2$ correspond to solutions of \eqref{eq:dglobal} radially
symmetric in $z$. Suppose that $D=W_1-W_2$ or that $D$ solves the
equation obtained by linearizing \eqref{eq:subcyl} at $W_1$. In the
latter case, assume that $D=D(x,\theta)$ is even about the equator,
has at most polynomial growth in $x$ and is smooth up to the poles
in the one-sided sense. If $(D(0),e)_a=(D_x(0),e)_a=0$,
then $D$ vanishes identically.
\end{proposition}
\begin{proof}
By Lemma~\ref{lem:secant}, $D_{xx}=A(x)D$, where $A=A_B+\delta$.
We use quadratic forms since for $n=1$ multiplication by $1/c$
need not map smooth functions into $L^2(c^n\dd y)$. Set
\[
 q=(D,e)_a,\qquad R=D-qe,\qquad r=\|R\|_a,\qquad h=R/r
 \quad\text{when }r>0.
\]
Set $d_1=(Ae,e)_a$, $C_1=(Ae,h)_a$ and
$\Lambda=(Ah,h)_a+\|h_x\|_a^2$. Differentiating $D=qe+rh$ twice
and using $(h,h_x)_a=0$, we obtain
\[
 q''=d_1 q+C_1r,\qquad r''=\Lambda r+C_1 q.
\]
Let $\mu_0=-\lambda_1-\kappa>0$. We claim that for a uniform
$\epsilon>0$,
\begin{equation}\label{eq:cone}
 \Lambda-d_1-\mu_0\ge\epsilon,\qquad
 \Lambda+d_1+\mu_0-2|C_1|\ge\epsilon .
\end{equation}
Indeed, by \eqref{eq:delta}, $\Lambda\ge\lambda_2+\delta(x,0)$ and
$d_1\le\lambda_1+\delta(x,0)+\mathcal E$. Thus the first expression
is at least $\lambda_2+\kappa-\mathcal E>0$. Applying $A\ge A_B$
to $h\pm e$ bounds the second below by $\lambda_2-\kappa>0$.

Consider $K=r'^2-q'^2-\mu_0q^2$. Where $r,r'>0$,
\[
 \frac{K'}{2rr'}=\Lambda-(d_1+\mu_0)\sigma\tau+C_1(\sigma-\tau),
 \qquad \sigma=q/r,\quad \tau=q'/r'.
\]
The right-hand side is affine in each variable separately. By
\eqref{eq:cone} it is at least $\epsilon$ at the four vertices of
$[-1,1]^2$, hence throughout the square. Taking $\tau=0$ also
gives $\Lambda-|C_1|\ge\epsilon$.

Suppose $r(0)>0$. Reversing $x$ if necessary, assume $r'(0)\ge0$.
If $r'(0)=0$, then $r''(0)=\Lambda(0)r(0)>|q''(0)|$.
If instead $r(0)=0$ and $R_x(0)\ne0$, we have
$r'(0+)=\|R_x(0)\|_a>0$. In each case, since $q(0)=q'(0)=0$,
we have $r,r',K>0$ and $|q|<r$ immediately to the right of zero.
These inequalities persist for all $x>0$. In fact $K>0$ implies
$|q'|<r'$, and hence $|q|<r$ by integration, while
$K'\ge2\epsilon rr'$ and $r''\ge(\Lambda-|C_1|)r\ge\epsilon r$.
This forces exponential growth of $r$, a contradiction.

Thus $D(0)=D_x(0)=0$. By interior analytic elliptic regularity
\cite{Morrey}, $W_1,W_2$ and $D$ are analytic in the open strip.
Successively differentiating $D_{xx}=A(x)D$ gives
$\partial_x^jD(0,\cdot)=0$ for all $j$. Hence $D\equiv0$ by
analyticity and continuity up to the poles.
\end{proof}

Comparing $W$ with its reflection about any critical point of $q_W$
shows that $W$ is symmetric about this point. If $q_W$ is constant,
comparison with every translate of $W$ shows that $W$ is independent of $x$.

\subsection{Classification of critical singular solutions}\label{sec:dham}

Set $\Phi=\Phi_{\pc}$ and $\gamma_*=(\Phi,e)_a$.
By Proposition~\ref{th:cone}, $W_1$ and $W_2$ agree up to translation
in $x$ if $q_{W_1}$ and $q_{W_2}$ have a common critical value.
To prove Theorem~\ref{thm:global}\textup{(2)}, we first construct
periodic solutions bifurcating from $\Phi$.

By Lemma~\ref{lem:homogeneous} with $b=n/2$, the first two eigenvalues
of $L_\Phi$ are $-\omega_0^2<0$ and $1$. Denote by $e_0$ the positive
first eigenfunction normalized in $L^2((0,\pi),a\dd\theta)$.

A period $2L$ in $x$ corresponds to
$u(\delta_{e^L}\xi)=e^{-nL}u(\xi)$. For such solutions write
$W(x,\theta)=w(\tau,\theta)$, where $\tau=\pi x/L$ and
$\lambda=(\pi/L)^2$. Fix $(n+2)/2<q<n+1$.
On $\Sph^1\times\Sph^{n+1}$ we consider functions $w$ depending
only on $\tau$ and $\theta$ and satisfying
$w(-\tau,\theta)=w(\tau,\theta)=w(\tau,\pi-\theta)$. Let $\mathcal X$ and
$\mathcal Y$ consist of such functions with $\partial_\tau^k w$
in $W^{2,q}$ and $L^q$, respectively, for $k=0,1,2$.
We use the norms
\[
 \|w\|_{\mathcal X}=\sum_{k=0}^2\|\partial_\tau^k w\|_{W^{2,q}},
 \qquad
 \|w\|_{\mathcal Y}=\sum_{k=0}^2\|\partial_\tau^k w\|_{L^q}.
\]
For $\lambda>0$ and $w\in\mathcal X$ with $\min w>0$, set
\[
 \mathcal F(\lambda,w)=-\lambda w_{\tau\tau}
 -\Delta_{\Sph^{n+1}}w+b^2w-\frac{w^p}{4\sin\theta}.
\]
We use the next lemma to construct and continue the periodic solutions.

\begin{lemma}\label{lem:periodic-operator}
On $(0,\infty)\times\{w\in\mathcal X:\min w>0\}$, the map
$\mathcal F$ is real analytic into $\mathcal Y$ and
$\mathcal F_w:\mathcal X\to\mathcal Y$ is Fredholm of index zero.
The zeros of $\mathcal F(\lambda,\cdot)$ correspond via
$u=\rho^{-n}w(\sqrt\lambda\,x,\theta)$ to smooth solutions of
\eqref{eq:dglobal} for which $W$ is $2L$-periodic and has the stated
symmetries. The same correspondence holds for the linearized equations.
\end{lemma}

\begin{proof}
The embedding $W^{2,q}\hookrightarrow C^0$ is compact, so
$w\mapsto(w,w_\tau,w_{\tau\tau})$ is compact from $\mathcal X$
to $(C^0)^3$. Since $1/\sin\theta\in L^q$, the chain rule and
analyticity of the power function on $(0,\infty)$ show that
$w\mapsto w^p/(4\sin\theta)$ is real analytic into $\mathcal Y$
with compact derivative. The linear part of $\mathcal F$ commutes
with $\partial_\tau$ and is invertible by elliptic regularity.
Thus $\mathcal F_w$ is Fredholm of index zero.

If $\mathcal F(\lambda,w)=0$, then $U=R^{-b}W$ satisfies
$-\Delta U=U^p/(4|Y|)$ weakly off zero and gives a smooth solution
on the punctured group as in Proposition~\ref{pr:fastexistence}.
Conversely, for smooth solutions with the prescribed symmetries,
the second derivatives in local coordinates on $\Sph^{n+1}$ are
$O(1/\sin\theta)$ near the poles. The same bound holds after
differentiation in $\tau$. Thus $w\in\mathcal X$,
and \eqref{eq:subcyl} gives $\mathcal F(\lambda,w)=0$. The same
argument applies to the linearized equations.
\end{proof}

We call $W$ normalized if it corresponds to a solution of
\eqref{eq:dglobal}, is nonconstant, even and $2L$-periodic in $x$,
and is nonincreasing on $(0,L)$ for each $\theta$.
We first construct such solutions near $\Phi$.

\begin{lemma}\label{lem:localbranch}
There is a smooth local branch $(\lambda_A,w_A)$ of solutions of
$\mathcal F=0$ with
\begin{equation}\label{eq:curve}
 w_A=\Phi+A e_0\cos\tau+O(A^2),\qquad \lambda_A\to\omega_0^2 .
\end{equation}
The expansion holds in $\mathcal X$. For small $A>0$, the functions
$w_A(\sqrt{\lambda_A}x,\theta)$ are normalized.
\end{lemma}

\begin{proof}
Clearly $\mathcal F(\lambda,\Phi)=0$. Since
$\mathcal F_w(\lambda,\Phi)(f\cos k\tau)=[(L_\Phi+\lambda k^2)f]\cos k\tau$
and $-\omega_0^2$ is the only nonpositive eigenvalue of $L_\Phi$,
$(L_\Phi+\omega_0^2k^2)f=0$ with $f\ne0$ implies $k=1$ and
$f$ is a multiple of $e_0$. Since $e_0$ is symmetric by simplicity,
the kernel at $\lambda=\omega_0^2$ is spanned by
$\varphi=e_0(\theta)\cos\tau$. Define the continuous linear
functional on $\mathcal Y$ by
\[
 \ell(g)=\int_0^{2\pi}\int_0^\pi
          a(\theta)g(\tau,\theta)\varphi(\tau,\theta)
          \dd\theta\dd\tau .
\]
By integration by parts, $\ell(\mathcal F_w Z)=0$ for every
$Z\in\mathcal X$. Since $\mathcal F_w$ is Fredholm of index zero
by Lemma~\ref{lem:periodic-operator} and its kernel is one-dimensional,
its range equals $\ker\ell$. Since
$\mathcal F_{\lambda w}\varphi=-\varphi_{\tau\tau}=\varphi$
and $\ell(\varphi)>0$, the transversality condition holds.
The Crandall--Rabinowitz theorem \cite{CR} gives \eqref{eq:curve}
with $A$ the coefficient of $\varphi$.
Translation by $\pi$ interchanges $A$ and $-A$.

Let $r_A=w_A-\Phi-A\varphi$. By the embedding $W^{2,q}\hookrightarrow C^0$,
$\|\partial_{\tau\tau}r_A\|_\infty\le CA^2$. Since $\partial_\tau r_A$
vanishes at $0$ and $\pi$, integration from the nearer endpoint gives
$|\partial_\tau r_A|\le CA^2\sin\tau$ on $[0,\pi]$.
Thus $-\partial_\tau w_A\ge A(\min e_0-CA)\sin\tau>0$ in $(0,\pi)$
for small $A>0$.
\end{proof}

We use the minimum of $q_W$ as a local parameter.

\begin{lemma}\label{lem:localparameter}
If $W$ is a normalized $2L$-periodic solution, then $W_x<0$ on $(0,L)$ and
\begin{equation}\label{eq:faceder}
 W_{xx}(0,\theta)<0,\qquad W_{xx}(L,\theta)>0
                \quad(0\le\theta\le\pi).
\end{equation}
The minimum $\gamma=q_W(L)$ determines the normalized solution $W$
uniquely. Locally, $(w,L)$ depends real analytically on $\gamma$.
\end{lemma}

\begin{proof}
The function $-W_x$ is a nonzero nonnegative weak supersolution of
$-\partial_x^2-\Delta_{\Sph^{n+1}}+b^2$ on $(0,L)\times\Sph^{n+1}$.
Thus $W_x<0$ also at the poles. Comparing on $(0,L/2)$ and $(L/2,L)$
with the solutions of $-f''+b^2f=0$ which equal $\min_\theta (-W_x(L/2,\theta))$
at $L/2$ and vanish at $0$ and $L$, respectively, we get
$-W_x\ge c\sin(\pi x/L)$. This proves \eqref{eq:faceder}. In particular,
$2L$ is the least period and the strict decrease persists for nearby
solutions in $\mathcal X$.

Consider the mapping
\[
 (w,L)\longmapsto\big(\mathcal F((\pi/L)^2,w),(w(\pi,\cdot),e)_a\big).
\]
By Lemma~\ref{lem:periodic-operator}, its derivative has index zero
since we have added one scalar variable and one scalar equation.
If $(Z,\ell)$ lies in its kernel,
then $\mathcal F_w Z=(2\pi^2\ell/L^3)\mathcal F_\lambda$ and
$(Z(\pi),e)_a=0$. Differentiating at fixed $x$ gives the Jacobi field
\[
 \eta(x,\theta)=Z(\pi x/L,\theta)-(\ell/L)xW_x(x,\theta).
\]
It is smooth up to the poles and grows at most linearly.
Since $Z_\tau$ and $W_x$ vanish at the corresponding endpoints,
\begin{equation}\label{eq:phys}
 \eta_x(0)=0,\qquad \eta_x(L)=-\ell W_{xx}(L),\qquad
 (\eta(L),e)_a=0 .
\end{equation}
By \eqref{eq:phys} and $W_x(L)=0$, we have
$(\eta(L)+\ell W_x(L),e)_a=(\eta_x(L)+\ell W_{xx}(L),e)_a=0$.
Thus $\eta=-\ell W_x$ by Proposition~\ref{th:cone}. Differentiating at
zero and using \eqref{eq:faceder} gives $\ell=0$, hence $Z=0$.
The implicit function theorem gives the local parametrization.
Given two normalized solutions with the same $\gamma$, translate each
by half its least period so that its minimum occurs at $x=0$. Both
now satisfy $q_W(0)=\gamma$ and $q_W'(0)=0$, so they agree by
Proposition~\ref{th:cone}. Their least periods are equal, hence
the original solutions also agree.
\end{proof}

We next find the ranges of $\min q_W$ and $\max q_W$.
We make no claim of uniqueness for a prescribed period or a prescribed
minimum at the equator.

\begin{proposition}\label{pr:periodicfamily}
For each $0<\gamma<\gamma_*$ there is a unique normalized solution
$W_\gamma$ with $\min_x q_{W_\gamma}(x)=\gamma$. Its least period $T_\gamma$,
the function $W_\gamma(T_\gamma\tau/(2\pi),\theta)$ and
$\mathscr H(W_\gamma)$ depend real analytically on $\gamma$.
The maxima $q_{W_\gamma}(0)$ fill the interval $(\gamma_*,(W_B(0),e)_a)$.
\end{proposition}

\begin{proof}
Let $\mathcal J$ be the set of values $\min_x q_W(x)$ in $(0,\gamma_*)$ for
normalized $W$. It is open by Lemma~\ref{lem:localparameter}. By
Lemma~\ref{lem:localbranch}, it contains an interval ending at
$\gamma_*$ since \eqref{eq:curve} gives $\min_x q_W(x)=\gamma_*-(e_0,e)_a A+O(A^2)$.

Suppose $\gamma_j\in\mathcal J$ and $\gamma_j\to\gamma\in(0,\gamma_*)$.
Set $L_j=T_{\gamma_j}/2$ and translate $W_{\gamma_j}$ by $L_j$
so that its minimum occurs at $x=0$.
Lemma~\ref{lem:ang}, $q_{W_{\gamma_j}}\ge\gamma_j$ and Harnack's
inequality give uniform upper and positive lower bounds.
If $L_j\to0$, the limit is independent of $x$, hence equal to
$\Phi$, contradicting $\gamma<\gamma_*$.
Suppose $L_j\to\infty$. By Lemma~\ref{lem:annular}, passing to
a subsequence, we obtain a limit $V$ even in $x$, nondecreasing
for $x>0$, with $q_V(0)=\gamma$. For each $\theta$ the limit of
$V(x,\theta)$ as $x\to\infty$ exists. Applying the same lemma to
translates of $V$, we see that this limit solves \eqref{eq:angular-intro}
and hence equals $\Phi$. Thus $0<V\le\Phi$ for all $x$.
Multiplying \eqref{eq:subcyl} for $V$ by $\Phi$ and integrating by
parts, we obtain from \eqref{eq:angular-intro} and $2b=n$ that
\[
 \frac{d^2}{dx^2}\int_0^\pi aV\Phi\dd\theta
 =\int_0^\pi dV\Phi(\Phi^{p-1}-V^{p-1})\dd\theta\ge0 .
\]
The integral on the left is bounded and convex on $\R$, hence constant.
It follows that $V=\Phi$, contradicting $q_V(0)=\gamma<\gamma_*$.
Hence $L_j\to L\in(0,\infty)$ along a subsequence. Denote the
corresponding limit by $V$. Then $W(x,\theta)=V(x+L,\theta)$
has its maximum at $x=0$ and is normalized with $\min_x q_W(x)=\gamma$.
Thus $\mathcal J=(0,\gamma_*)$.

By uniqueness, the local families define one analytic family.
For every solution of \eqref{eq:dglobal}, the calculation leading
to \eqref{eq:subenergy} gives $E'(x)=0$ since $2b=n$. Thus
$\mathscr H(W)=-E(x)$ is independent of $x$.
Averaging \eqref{eq:intro-H} over a period in $\tau$ and using
$W^{2,q}\hookrightarrow H^1$ gives analyticity of the Hamiltonian.
Interior estimates for the linear equations satisfied by the difference
quotients in $\gamma$ at fixed $x$ give smooth convergence on compact annuli.

As $\gamma\uparrow\gamma_*$, uniqueness and \eqref{eq:curve} give
$W_\gamma\to\Phi$ uniformly and $T_\gamma\to2\pi/\omega_0$.
Also $q_{W_\gamma}(0)>\gamma_*$ near this endpoint, hence everywhere
by continuity, since equality would give $W_\gamma=\Phi$ by
Proposition~\ref{th:cone}.

As $\gamma\downarrow0$, Harnack's inequality and compactness give
$W_\gamma(x+T_\gamma/2,\theta)\to0$ locally smoothly. Thus
$T_\gamma\to\infty$ and $\mathscr H(W_\gamma)\to0$. Any limit of
$W_\gamma$ is positive, even and nonincreasing for $x>0$.
By monotonicity the limits as $x\to\pm\infty$ are zero, since the only
other possible limit is $\Phi$ and
$\mathscr H(\Phi)=(1/2-1/(p+1))\int_0^\pi d\Phi^{p+1}\dd\theta>0$.
The corresponding solution is $o(\rho^{-n})$ at zero, hence removable
by \cite[Theorem~1.1]{XY}. Since $u\le C/(1+\rho^n)$, it is a
Jerison--Lee solution by \cite{CLMR} (see also \cite{Li,LLM}).
Radial symmetry in $z$ and evenness in $t$ place its unique maximum
at the origin. In cylinder coordinates the limit is
$W_B(x-2\log\lambda,\theta)$ for some $\lambda>0$, where $W_B$ is
given by \eqref{eq:bub}. Evenness in $x$ gives $\lambda=1$.

By Lemma~\ref{lem:ang}, $q_{W_\gamma}(0)<(W_B(0),e)_a$.
The asserted range of the maxima now follows from continuity
and the two endpoint limits.
\end{proof}

In view of the endpoint limits, to prove that
$\frac{d}{d\gamma}\mathscr H(W_\gamma)>0$ it suffices to show
that this derivative never vanishes.
Let $W=W_\gamma$, $L=T_\gamma/2$, and write
$P=pW^{p-1}/(4c)$, $A(x)=A_B+B-P(x,\cdot)$. At $x=0$ set
$k(y)=-W_{xx}(0,y)>0$. We first establish the following estimate,
which is inspired by \cite{WY}.

\begin{proposition}\label{pr:energygap}
If $f\ne0$ belongs to the form domain of $A(0)$ and $(f,k)_a=0$,
then $(A(0)f,f)_a>0$.
\end{proposition}
\begin{proof}
We first show that
\begin{equation}\label{eq:korder}
 k_y\ge0,\qquad (k/e)_y\le0 .
\end{equation}
Let $D=-W_x$. Then $D>0$ for $0<x<L$, $D(0)=D(L)=0$ and
$(-\partial_x^2+A(x))D=0$. Differentiating in $y$ gives
\[
 (-\partial_x^2+A(x)+2b/c^2)D_y=P_y D\ge0 .
\]
Let $\Omega=(0,L)\times I$ and let $\varphi\in C^\infty(\overline\Omega)$
vanish at $x=0,L$. By \eqref{eq:faceder}, $D_x(0,y)>0$ and
$D_x(L,y)<0$. Thus $\varphi^2/D$ extends smoothly to $x=0,L$
and vanishes there. Moreover, $D_y(x,0)=0$ and $a(\pi/2)=0$.
Multiplying the equation for $D$ by $\varphi^2/D$ and integrating
by parts, we obtain
\[
 \begin{aligned}
 \int_\Omega a\big[|\nabla\varphi|^2+(b^2-P)\varphi^2\big]
 =\int_\Omega a\big[|\nabla\varphi|^2-
      \nabla D\cdot\nabla(\varphi^2/D)\big]=\int_\Omega aD^2|\nabla(\varphi/D)|^2\ge0.
 \end{aligned}
\]
By approximation, the inequality holds for all $\varphi$ in the
form domain vanishing at $x=0,L$.

We have $D_y=0$ at $x=0,L$ and at $y=0$.
At the pole, $D_y=(b+1)D/S\ge0$. Hence $(D_y)^-=0$ on $\partial\Omega$.
Since $(D_y)^-=O(c)$ near the pole, $a((D_y)^-)^2/c^2$ is integrable.
Multiplying the equation for $D_y$ by $-(D_y)^-$ and using the above
inequality with $\varphi=(D_y)^-$, we obtain
\[
 2b\int_\Omega\frac{a}{c^2}((D_y)^-)^2
 \le -\int_\Omega aP_yD(D_y)^-\le0.
\]
Thus $D_y\ge0$. Dividing by $x$ and letting $x\downarrow0$ yields
$k_y\ge0$.

We next prove that $(D/e)_y\le0$. Let $v=e'/e$ and
$\mathcal B_1=\partial_y-v$. Since $A_Be=\lambda_1 e$, we have
\[
 \mathcal B_1^*=-\partial_y+2b\tan y-v,\qquad
 \mathcal B_1^*\mathcal B_1=A_B-\lambda_1
 \quad\text{in }L^2(a\dd y).
\]
Set $A^\sharp=\mathcal B_1\mathcal B_1^*+\lambda_1=A_B+2b/c^2-2v'$.
For any smooth $\psi$ vanishing at $0$ and near $\pi/2$, let
$h(y)=e(y)(C+\int_0^y\psi(r)/e(r)\dd r)$, where $C$ is chosen
so that $(h,e)_a=0$. Then $\mathcal B_1h=\psi$. By the definition
of $\lambda_2$ and integration by parts,
\[
 (\lambda_2-\lambda_1)\|h\|_a^2\le\|\psi\|_a^2
 = (h,\mathcal B_1^*\psi)_a\le\|h\|_a\|\mathcal B_1^*\psi\|_a.
\]
It follows that $\|\mathcal B_1^*\psi\|_a^2\ge
(\lambda_2-\lambda_1)\|\psi\|_a^2$, i.e.,
$(A^\sharp\psi,\psi)_a\ge\lambda_2\|\psi\|_a^2$.

Since $A(x)=A_B+\delta$, applying $\mathcal B_1$ to the equation
for $D$ and using \eqref{eq:delta}, we obtain
\[
 (-\partial_x^2+A^\sharp+\delta)\mathcal B_1D=-\delta_yD\le0.
\]
Integrating the equation for $e$ at the pole as in \eqref{eq:subpole}
gives $v(\pi/2)=b+1$. Since $S=8b^2 W^{-1/b}\ge1$ at the pole
by \eqref{eq:press}, $\mathcal B_1D=(b+1)(1/S-1)D\le0$ there.
Thus $Z=(\mathcal B_1D)^+$ vanishes on the boundary of $(0,L)\times I$. Testing by $Z$ gives
$0\ge\int_0^L(\|Z_x\|_a^2+\lambda_2\|Z\|_a^2)\dd x$.
Indeed, cutting off where $c<\eps$ gives an error of order
$\eps^{n+1}$ since $Z=O(c)$ there. Hence $e(D/e)_y=\mathcal B_1D\le0$.
Dividing by $x$ and letting $x\downarrow0$ proves \eqref{eq:korder}.

Write $f=(1+t^2)^{(n-1)/2}g$ as in \eqref{eq:formB} and let
$\mathbb E_\mu$ denote the average with respect to $\dd\mu$.
The condition $(f,k)_a=0$ reads $\mathbb E_\mu(gJ)=0$, where
\[
 J(t)=\frac{1-t^2}{(1+t^2)^{(n+3)/2}}k(2\arctan t).
\]
By the Cauchy--Schwarz inequality,
\[
 (\mathbb E_\mu g)^2
 =\left(\mathbb E_\mu\left[g\left(1-\frac{\mathbb E_\mu J}{\mathbb E_\mu(J^2)}J\right)\right]\right)^2
 \le\mathbb E_\mu(g^2)\left(1-\frac{(\mathbb E_\mu J)^2}{\mathbb E_\mu(J^2)}\right).
\]
By the Poincar\'e inequality in the proof of Lemma~\ref{lem:gap},
\[
 \mathbb E_\mu[(1-t^2)|g'|^2]\ge(4n+2)\big(\mathbb E_\mu(g^2)-(\mathbb E_\mu g)^2\big)
 \ge(4n+2)\frac{(\mathbb E_\mu J)^2}{\mathbb E_\mu(J^2)}\mathbb E_\mu(g^2).
\]

To estimate the last quotient, let $h=(1-t^2)^{(n+5)/2}$.
By \eqref{eq:korder}, $J/h=k(2\arctan t)(1-t^4)^{-(n+3)/2}$
is increasing. On the other hand, $J=(k/e)(e/\varphi_+)w
\exp(3s_0/(1+s_0))$ is decreasing by \eqref{eq:korder} and the proof
of Lemma~\ref{lem:gap}, since $w\exp(3s_0/(1+s_0))$ is decreasing.
Set $H=(\mathbb E_\mu J/\mathbb E_\mu h)h$. Then $J-H$ changes sign from
negative to positive at some $t_0$. Since $J+H$ is decreasing,
$(J-H)[J+H-(J+H)(t_0)]\le0$. Integrating and using $\mathbb E_\mu(J-H)=0$
gives $\mathbb E_\mu(J^2)\le\mathbb E_\mu(H^2)$. Thus
\[
 (4n+2)\frac{(\mathbb E_\mu J)^2}{\mathbb E_\mu(J^2)}
 \ge (4n+2)\frac{(\mathbb E_\mu h)^2}{\mathbb E_\mu(h^2)}
 \ge 4n+2-\frac{\mathbb E_\mu[(1-t^2)|h'|^2]}{\mathbb E_\mu(h^2)}\ge3n .
\]
Here we used the same Poincar\'e inequality for $h$ and the identity
\[
 \frac{\mathbb E_\mu[(1-t^2)|h'|^2]}{\mathbb E_\mu(h^2)}
 =(n+5)^2\frac{\int_0^1 t^2(1-t^2)^{2n+3}\dd t}
                   {\int_0^1(1-t^2)^{2n+4}\dd t}
 =\frac{(n+5)^2}{4n+8}\le n+2,
\]
where the last equality follows by integration by parts.
It follows from \eqref{eq:formB} and $P\le B$ that
$2(A(0)f,f)_a\ge2Q_B[f]\ge\int w g^2\dd\mu>0$.
\end{proof}
We can now apply the variation argument of \cite[Proposition~6.2]{WY}
to determine the sign of the derivative of the Hamiltonian.
\begin{proposition}\label{pr:ham}
For $0<\gamma<\gamma_*$ one has
$\frac{d}{d\gamma}\mathscr H(W_\gamma)>0$.
\end{proposition}
\begin{proof}
Let $\eta=\partial_\gamma W_\gamma$ at fixed $x$. Then \eqref{eq:phys}
holds with $L'(\gamma)$ in place of $\ell$ and the last condition
replaced by $(\eta(L),e)_a=1$. Suppose that
$d\mathscr H(W_\gamma)/d\gamma=0$. Differentiating \eqref{eq:intro-H}
at $x=0,L$ and using $W_x=0$ there, we obtain
\[
 (\eta(0),k)_a=0,\qquad (\eta(L),W_{xx}(L))_a=0 .
\]
Here we used the equation for $W$ to integrate by parts in $y$.
Set
\[
 E_1(x)=\|\eta_x\|_a^2-(A(x)\eta,\eta)_a,\qquad N(x)=\|\eta\|_a^2 .
\]
Since $\eta_x(0)=0$, Proposition~\ref{pr:energygap} gives
$E_1(0)\le0$. Using $\eta_{xx}=A(x)\eta$ we get
\[
 E_1'=-(A'(x)\eta,\eta)_a\le0,\qquad
 N''=4\|\eta_x\|_a^2-2E_1\ge0 ,
\]
where we used $A'(x)=-P_x>0$ for $0<x<L$. All the integrals are
finite since the weight $c^n$ absorbs the singularity $1/c$.
On the other hand $N'(0)=N'(L)=0$ by the boundary conditions and
the two orthogonality relations. Hence $N''=0$, $\eta_x=0$ and
$E_1=0$. The formula for $E_1'$ then gives $\eta=0$, contradicting
$(\eta(L),e)_a=1$. Thus the derivative never vanishes, and its
sign follows from the endpoint values of the Hamiltonian.
\end{proof}

\begin{proof}[Proof of Theorem~\ref{thm:global}\textup{(2)}]
Let $u$ be a global singular solution with $p=\pc$.
Then \eqref{eq:dglobal} holds by \cite[Corollary~1.1]{XY}.
By Proposition~\ref{main} and Lemma~\ref{lem:subcentral}, we can write
$u=\rho^{-n}W(x,\theta)$ with $W(x,\pi-\theta)=W(x,\theta)$.

If $q_W$ had no critical point, it would be strictly monotone.
By Lemma~\ref{lem:annular}, translates of $W$ have subsequential
limits at both ends. Since $q_W$ is bounded and monotone, each
limit has constant projection and is therefore independent of $x$
by Proposition~\ref{th:cone}. By \eqref{eq:dglobal} and
Lemma~\ref{lem:homogeneous}, both limits equal $\Phi$, contradicting
strict monotonicity.

Any critical value of $q_W$ lies in $(0,(W_B(0),e)_a)$ by
Lemma~\ref{lem:ang}. By Proposition~\ref{pr:periodicfamily}, it is
either $\gamma_*$ or the minimum or maximum of some $q_{W_\gamma}$.
We translate the solutions in $x$ so that the corresponding critical
points of their projections coincide. Proposition~\ref{th:cone} then
gives either $W=\Phi$, in which case $u=U_{\pc}$, or
$W(x,\theta)=W_\gamma(x+\tau,\theta)$ for some $\tau\in\R$.
In the latter case, $\gamma=\min_x q_W(x)$ is unique and $\tau$
is unique modulo the least period $T_\gamma$. Since $x=2\log\rho$,
this gives the asserted classification.

The proof of Proposition~\ref{pr:periodicfamily} shows that
\eqref{eq:intro-H} is independent of $x$ and that
$\mathscr H(W_\gamma)$ tends to $0$ as $\gamma\downarrow0$ and to
$\mathscr H(\Phi)$ as $\gamma\uparrow\gamma_*$. By
Proposition~\ref{pr:ham}, $\frac{d}{d\gamma}\mathscr H(W_\gamma)>0$,
which proves strict monotonicity.
\end{proof}

\subsection{Uniqueness of fast-decaying subcritical solutions}\label{subsec:fastunique}

We return to $\ps<p<\pc$. By Propositions~\ref{pr:fastdecay}
and~\ref{pr:fastexistence}, the limit in \eqref{eq:fastdecay}
can be any positive number. To complete the proof of
Theorem~\ref{thm:global}\textup{(1)}, we show that this limit
determines $u$ uniquely.

\begin{proposition}\label{pr:fastunique}
Let $u_1$ and $u_2$ be global singular solutions satisfying
\eqref{eq:fastdecay}. If $u_1/\Gamma$ and $u_2/\Gamma$ have the same
limit at infinity, then $u_1\equiv u_2$. In general, there is a unique
$r>0$ such that $u_2(\xi)=r^\alpha u_1(\delta_r\xi)$.
\end{proposition}

Here $n/2<b<n$. Since $b(n-b)+(b-n/2)^2=n^2/4$, removing the
first order term in \eqref{eq:subcyl} allows us to use the comparison
operator $A_B$ of Section~\ref{sec:dglobal}, with $B=n(n+2)/(2c(1+c))$.
As before, $y=\pi/2-\theta$ and $c=\cos y$.

To compare $W^{p-1}$ with $W_B(0,y)^{\pc-1}=2n^2/(1+c)$, we
first show that $\log U$ is strictly subharmonic in the $(s,t)$ plane.
The convexity of $\log\Phi_p$ gives the sign of
$\Delta\log U$ near the origin, where $\Delta=\partial_{ss}+\partial_{tt}$.

\begin{lemma}\label{lem:fastpositive}
Let $u(z,t)=U(s,t)$ be a global singular solution satisfying
\eqref{eq:fastdecay}. Then
\[
 (\log\Phi_p)_{yy}>0\quad\text{on }[0,\pi/2],\qquad
 \Delta\log U>0\quad\text{in }\{s>0\}.
\]
\end{lemma}

\begin{proof}
Differentiating \eqref{eq:angular-intro}, we have
\[
 (L_{\Phi_p}+n/c^2)(\Phi_p)_y=\frac{\Phi_p^p}{4c}\tan y>0
 \qquad(0<y<\pi/2).
\]
By Lemma~\ref{lem:homogeneous}, $(\Phi_p)_y$ vanishes at the equator
and is positive at the pole. Testing the above equation by the negative
part and using \eqref{eq:subindex}, we obtain
$(\Phi_p)_y\ge0$. By the strong maximum principle and the Hopf lemma,
$v=(\log\Phi_p)_y>0$ in $(0,\pi/2)$ and $v'(0)>0$.

We claim that $v'>0$ on $[0,\pi/2]$. In fact,
$v'=b(n-b)+n\tan y\,v-v^2-\Phi_p^{1/b}/(4c)$.
Expanding at the pole gives
$(n+1)v'(\pi/2)=b(n-b)+(n/b-1)v(\pi/2)^2>0$.
Differentiating and eliminating $\Phi_p^{1/b}$, we get
\[
 v''=\big((n+1)\tan y+(1/b-2)v\big)v'
        +(b+v^2/b)(v-(n-b)\tan y).
\]
If $(y_1,y_2)$ is a component of $\{v'<0\}$, then
$v''(y_1)\le0\le v''(y_2)$, which implies
$v(y_1)\le (n-b)\tan y_1<(n-b)\tan y_2\le v(y_2)$, a contradiction.
Thus $v'\ge0$. At any interior zero of $v'$ we would have
$v''=0$ and $v'''=-(b+v^2/b)(n-b)\sec^2y<0$. This proves the claim.

We next prove the second assertion. Set
\[
 f=\log U,\quad F=U^{p-1}/4,\quad Z=\Delta f,\quad
 E=|\nabla f|^2,\quad Y=U^{-2/n}Z .
\]
Since $s(Z+E)+nf_s=-F$, we have
\begin{align*}
 n\nabla f_s&=-(Z+E)(1,0)-s(\nabla Z+2\nabla^2 f\,\nabla f)-(p-1)F\nabla f,\\
 s\Delta Z+(n+2)Z_s+2s\nabla f\cdot\nabla Z
    &=-2s|\nabla^2 f|^2-4\nabla f_s\cdot\nabla f-(p-1)F(Z+(p-1)E).
\end{align*}
Substituting the first identity into the second and using $Z=U^{2/n}Y$,
we obtain
\begin{align}
 &\left(\Delta+\frac{n+2}{s}\partial_s+2\nabla f\cdot\nabla
            -\frac{2E}{n}-\frac{(\pc-p)F}{s}\right)Y \notag\\
 &\hspace{6mm}=-U^{-2/n}\left[
    Z^2+2\big|(\nabla^2 f-\tfrac2n\nabla f\otimes\nabla f)_0\big|^2
             +(\pc-p)^2\,FE/s\right]\le0 ,
 \label{eq:fastplanar}
\end{align}
where the subscript $0$ denotes the trace-free part in dimension two.

By Lemmas~\ref{lem:annular} and~\ref{lem:subends},
$R^2Z\to v'>0$ as $R\downarrow0$, uniformly up to the axis.
As $R\to\infty$, $U\sim CR^{-n}$ and $R^2Z\to0$ since $\log R$
is harmonic. Hence $Y>0$ near zero and $Y\to0$ at infinity.

To apply the minimum principle up to the axis, denote the operator in
\eqref{eq:fastplanar} by $\mathcal L_0$. On a fixed half-annulus set
$\psi=s^{-1}+C_1(C_2-e^{Kt})$ with $C_2>\max e^{Kt}$.
Since $p<\pc$, $\mathcal L_0(C_2-e^{Kt})<0$ for $K$ large.
Also $\mathcal L_0(s^{-1})=-ns^{-3}+O(s^{-2})$ near the axis.
Taking $C_1$ sufficiently large gives $\mathcal L_0\psi\le0$.
Let $a$ be the supremum of $Y^-$ on the two circular arcs.
Since $\mathcal L_0(Y+\epsilon\psi+a)\le0$ and $\psi\to\infty$
at the axis, the minimum principle gives $Y+\epsilon\psi+a\ge0$
throughout the half-annulus. Letting $\epsilon\downarrow0$ and
then exhausting the half-plane, we have $a\to0$ and hence $Y\ge0$.
By the strong minimum principle, $Z>0$.
\end{proof}

We next prove the analogue of Lemma~\ref{lem:ang} for solutions
with fast decay. This will allow us to compare the coefficient
in the equation for $W_1-W_2$ with $B$.

\begin{lemma}\label{lem:fastangular}
Let $u(z,t)=U(s,t)$ be a global singular solution satisfying
\eqref{eq:fastdecay} and set $W=R^bU$. For $x\in\R$ and $0<y<\pi/2$, we have
\[
 W^{p-1}\le\frac{2n^2}{1+c},\qquad
 0\le(\log W)_y\le b\tan(y/2).
\]
\end{lemma}

\begin{proof}
Write $f=\log U$, $Z=\Delta f$ and $E=|\nabla f|^2$.
By Lemma~\ref{lem:fastpositive}, $Z>0$. Completing the square in
$sf_s$ in the identity $s(Z+E)+nf_s=-U^{p-1}/4$, we obtain
\begin{equation}\label{eq:fastgrad}
 sU^{p-1}<n^2,\qquad
 1-\frac{s^2}{b^2}|\nabla\log(s^bU)|^2-\frac{sU^{p-1}}{2nb}
     =\frac{2s^2 Z}{nb}+\frac{(2b-n)s^2 E}{nb^2}>0 .
\end{equation}
We return to $(x,y)$ and use the Euclidean gradient in these variables.
Put $S=4nb W^{-1/b}$ and
\[
 \mathcal D=\partial_{xx}+\partial_{yy}+(n-2b)\partial_x-n\tan y\,\partial_y,
 \qquad
 G=1-|\nabla\log S|^2-\frac{2(1+S_y\sin y)}{cS}.
\]
Then $c^2G$ equals the left side of the second identity in
\eqref{eq:fastgrad}. Set $h=S_y+\sin y$ and $H=h/c$. We have
\begin{equation}\label{eq:fastpress}
 -\operatorname{div}(\sigma\nabla H)+(b+1)G\sigma H
       =(b+1)G\sigma \tan y,\qquad
 \sigma=e^{(n-2b)x}c^{n+2}S^{-2(b+1)} .
\end{equation}
Indeed, writing $\mathcal D_S=\mathcal D+n-b-
2(b+1)\nabla\log S\cdot\nabla+(b+1)|\nabla\log S|^2$ and
differentiating $\mathcal D S=-(n-b)S+n/c+(b+1)|\nabla S|^2/S$, we get
$\mathcal D_S S_y=nh/c^2$. Since
$\mathcal D_S(\sin y)=-(b+1)(G\sin y+2h/(cS))$, substituting $h=cH$
gives \eqref{eq:fastpress}.

We claim that $H\ge0$. By Lemma~\ref{lem:subcentral}, $H=0$ at $y=0$.
At the pole $S_y=-1$, so $H$ extends smoothly there and the flux
vanishes by the factor $c^{n+2}$. For $W=\Phi_p$, \eqref{eq:fastgrad}
holds since $Z=R^{-2}(\log\Phi_p)_{yy}>0$ by
Lemma~\ref{lem:fastpositive}. Canceling $e^{(n-2b)x}$ in
\eqref{eq:fastpress} and testing the resulting angular equation by
$-H^-$ proves the claim in this case.

As $x\to-\infty$, $H$ converges uniformly to the corresponding
function for $\Phi_p$, since $h$ vanishes at the pole and converges
with its derivatives. As $x\to+\infty$, the normalized annular estimates
give $S\asymp e^{(n-b)x/b}$ and $H=O(S)$ uniformly. In particular,
$\int_I\sigma H^2\dd y=O(e^{-nx})$. For any $\epsilon>0$ we have
$H+\epsilon\ge0$ at $x=-L$ for $L$ sufficiently large. Testing the
inequality for $H+\epsilon$ on $x>-L$ by $-(H+\epsilon)^-$ times
a squared cutoff at $+\infty$, the cutoff error tends to zero by
the last estimate. Letting $\epsilon\downarrow0$ proves the claim.

It follows from $(S-c)_y=cH\ge0$ and $S(x,0)>4b/n$ that
\[
 S>4b/n-1+c\ge1+c,\qquad W^{p-1}\le\frac{2n^2}{1+c},\qquad
 (\log W)_y\le b\tan(y/2).
\]
Here we used $4nb/(4b/n-1+c)\le 2n^2/(1+c)$.
To show $W_y\ge0$, set $\mathcal L=-\mathcal D+b(n-b)-pW^{p-1}/(4c)$.
Then
\[
 (\mathcal L+n/c^2)W_y=\frac{W^p}{4c}\tan y>0,\qquad
 \frac{(\mathcal L+n/c^2)W}{W}
      =\frac{n}{c^2}-\frac{W^{p-1}}{4bc}>0 .
\]
By symmetry $W_y(x,0)=0$, and at $y=\pi/2$ we have $W_y=W^p/(4n)$.
As $x\to-\infty$, $W_y/W\to(\log\Phi_p)_y\ge0$ by Lemma~\ref{lem:fastpositive}.
As $x\to+\infty$, $W_y/W\to0$ since $e^{(n-b)x}W$ tends to a positive
constant in $C^1$ by \eqref{eq:fastdecay} and Lemma~\ref{lem:annular}.
The above inequalities exclude a negative interior minimum of $W_y/W$.
\end{proof}

For the rest of this subsection let $u_i(z,t)=U_i(s,t)$, $i=1,2$,
be global singular solutions satisfying \eqref{eq:fastdecay}, and set
$W_i=R^bU_i$. We need the analogue of Lemma~\ref{lem:secant} for
the equation satisfied by $W_1-W_2$.

\begin{lemma}\label{lem:fastsecant}
For $x\in\R$ and $0<y<\pi/2$, we have
\begin{equation}\label{eq:fastdelta}
 P=\frac{p}{4c}\int_0^1((1-\tau)W_1+\tau W_2)^{p-1}\dd\tau,\qquad
 0<P\le B,\qquad 0\le P_y\le B' .
\end{equation}
The same estimates hold for $P=p\Phi_p^{p-1}/(4c)$.
\end{lemma}

\begin{proof}
Set $W_\tau=(1-\tau)W_1+\tau W_2$ and $P_\tau=pW_\tau^{p-1}/(4c)$.
By Lemma~\ref{lem:fastangular}, $P_\tau\le pn^2/(2c(1+c))\le B$ and
$0\le(W_\tau)_y\le b\tan(y/2)W_\tau$. Thus
$0\le(\log P_\tau)_y\le\tan y+\tan(y/2)=B'/B$.
It follows that $0\le(P_\tau)_y\le B'$. Integrating in $\tau$
gives \eqref{eq:fastdelta}. Letting $x\to-\infty$ and using
Lemmas~\ref{lem:annular} and~\ref{lem:subends} gives the bounds
for $\Phi_p$.
\end{proof}

If the limits in \eqref{eq:fastdecay} agree, the two Kelvin transforms
agree at the origin.
As in Section~\ref{subsec:fast}, let
$X=(Y,t)\in\R^{n+1}\times\R$ and $r=|X|$. Denote by $B_r$ the
Euclidean ball of radius $r$ centered at the origin and set
\[
 K_i(X)=r^{-n}U_i(|Y|/r^2,t/r^2),\qquad D=K_1-K_2,\qquad
 H(r)=r^{-n-1}\int_{\partial B_r}D^2 .
\]
We use the local expansion of $D$ at zero to determine the limit
of $rH'(r)/(2H(r))$ as $r\downarrow0$ and the leading term of
$\partial_r D$.

\begin{lemma}\label{lem:fastlimit}
Suppose $u_1\not\equiv u_2$ and the limits in \eqref{eq:fastdecay}
agree. Then $H(r)>0$ for small $r>0$ and
\[
 \frac{rH'(r)}{2H(r)}\longrightarrow j,\qquad
 \frac{D(r\,\cdot)}{\sqrt{H(r)}}\longrightarrow Y_j,\qquad
 \frac{r\partial_r D(r\,\cdot)}{\sqrt{H(r)}}\longrightarrow jY_j
 \quad\text{as }r\downarrow0,
\]
where $Y_j$ is a nonzero spherical harmonic of even degree $j\ge2$,
radial in $Y$ and even in $t$. The last two limits hold in
$L^2(\Sph^{n+1})$.
\end{lemma}

\begin{proof}
By \eqref{eq:fastdecay}, $K_1(0)=K_2(0)>0$ if we define $K_i$
at zero by continuity. With $\sigma=n+2-np$ as in the Kelvin transform,
subtracting the equations for $K_i$ gives
\[
 -\Delta D=\mathcal V D,\qquad
 \mathcal V(X)=\frac p{4|Y|r^\sigma}
 \int_0^1((1-\tau)K_1+\tau K_2)^{p-1}\dd\tau.
\]
As in Lemma~\ref{lem:subcentral}, the equation holds weakly across
$Y=0$ away from zero. It also holds at zero, since the estimates on
annuli give $r|\nabla K_i|\le C$ and hence
$\int_{\partial B_r}|\nabla K_i|\le Cr^n\to0$.

As $0<\sigma<1$, we may choose $(n+2)/2<q<\min\{n+1,(n+2)/(1+\sigma)\}$.
Since $K_i$ are bounded near zero, we have
\[
 \int_{B_1}|\mathcal V|^q\dd X
 \le C\int_0^1 r^{n+1-(1+\sigma)q}\dd r
       \int_0^\pi(\sin\theta)^{n-q}\dd\theta<\infty.
\]
Thus $D\in W^{2,q}_{\rm loc}(B_1)$ by interior estimates.
Fix $0<\delta<\min\{1,2-(n+2)/q\}$. By \cite[(1.3)]{HON},
$-\mathcal V\in K^{n+2,\delta}(B_1)$. Since $D\not\equiv0$ and
$\mathcal V\in L^{(n+2)/2}_{\rm loc}$, $D$ cannot vanish to infinite
order at zero by \cite{JK}. It follows from \cite{HON} that
\[
 D(X)=P_j(X)+O(|X|^{j+\delta/2}),
\]
where $P_j$ is a nonzero homogeneous harmonic polynomial of degree
$j$. Since $D(0)=0$ and $D$ is radial in $Y$ and even in $t$, $P_j$
has the same symmetries and $j$ is even with $j\ge2$.

Let $D_r(X)=r^{-j}D(rX)$. Then $D_r\to P_j$ uniformly on $B_2$ and
\[
 -\Delta(D_r-P_j)=r^2\mathcal V(rX)D_r,\qquad
 \|r^2\mathcal V(r\,\cdot)\|_{L^q(B_2)}
 =r^{2-(n+2)/q}\|\mathcal V\|_{L^q(B_{2r})}\to0.
\]
By interior estimates, $D_r\to P_j$ in $W^{2,q}(B_{3/2})$.
Since $q>(n+2)/2\ge 2(n+2)/(n+3)$, the trace theorem gives
$D_r\to P_j$ and $\partial_\nu D_r\to\partial_\nu P_j=jP_j$
in $L^2(\Sph^{n+1})$. Hence $r^{-2j}H(r)=\int_{\Sph^{n+1}}D_r^2
\to\int_{\Sph^{n+1}}P_j^2>0$. Differentiating
$H(r)=\int_{\Sph^{n+1}}D(r\omega)^2\dd\omega$, we obtain
\[
 \frac{rH'(r)}{2H(r)}
 =\frac{\int_{\Sph^{n+1}}D_r\,\partial_\nu D_r}
        {\int_{\Sph^{n+1}}D_r^2}\longrightarrow j.
\]
Since $\partial_\nu D_r(\omega)=r^{1-j}\partial_r D(r\omega)$,
we obtain the other two limits by dividing $D_r$ and $\partial_\nu D_r$
by $\|D_r\|_{L^2(\Sph^{n+1})}$. Here $Y_j=P_j/\|P_j\|_{L^2(\Sph^{n+1})}$.
\end{proof}

\begin{proof}[Proof of Proposition~\ref{pr:fastunique}]
Suppose $u_1\not\equiv u_2$ and the limits in \eqref{eq:fastdecay}
agree. We show that the conclusion of Lemma~\ref{lem:fastlimit}
is incompatible with $W_i\to\Phi_p$ as $x\to-\infty$ for $i=1,2$.
By \eqref{eq:subcyl} and $b(n-b)+(b-n/2)^2=n^2/4$, we have
\[
 F=e^{-(b-n/2)x}(W_1-W_2),\qquad
 F_{xx}=A(x)F,\qquad A(x)=A_B+B-P(x,\cdot).
\]
Write $F=qe+R_1$, where $q=(F,e)_a$, $R_1\perp e$, and let
$r_1=\|R_1\|_a$. By Lemma~\ref{lem:fastsecant}, the estimates
\eqref{eq:cone} hold with $\mu_0=-\lambda_1-\kappa$. Applying the
argument of Proposition~\ref{th:cone} with $x$ replaced by $-x$,
we see that once
\begin{equation}\label{eq:fastcone}
 r_1>0,\qquad r_1'<0,\qquad |q|<r_1,\qquad
 (r_1')^2-(q')^2-\mu_0q^2>0
\end{equation}
holds at some $x_0$, it holds for all $x<x_0$. Indeed, as $x$
decreases the last expression increases and $r_1''\ge\epsilon r_1$.

We now verify \eqref{eq:fastcone} for large $x$. Let $r=e^{-x}$,
$\Omega=(\cos y\,\omega',\sin y)$, $\omega'\in\Sph^n$. Then
\[
 F=e^{-nx/2}D(r\Omega),\qquad F_x=-\tfrac n2 F-e^{-nx/2}r\partial_rD(r\Omega).
\]
Set $a_F=\|F(x,\cdot)\|_a$ and $Z_j=Y_j/\|Y_j\|_a$. Since
$a_F^2=e^{-nx}H(r)/(2|\Sph^n|)$, Lemma~\ref{lem:fastlimit} gives
$F/a_F\to Z_j$ and $F_x/a_F\to-(n/2+j)Z_j$ in $L^2(a\dd y)$.
Put $q_j=(Z_j,e)_a$. Expanding $e$ in even spherical harmonics
and using $(A_B+B)Z_j=[n^2/4+j(j+n)]Z_j$ and \eqref{eq:three}, we obtain
\[
 j(j+n)q_j^2\le ((A_B+B)e,e)_a-n^2/4
 =\lambda_1+n/2+\mathcal E<n/2+\kappa .
\]
Hence $q_j^2<(3n+5)/(8n+16)<3/8$ since $j\ge2$.
Taking the inner products with $e$ gives $q/a_F\to q_j$ and
$q'/a_F\to-(n/2+j)q_j$. From $r_1^2=a_F^2-q^2$ and
$r_1r_1'=(F,F_x)_a-qq'$, we have
$r_1/a_F\to\sqrt{1-q_j^2}$ and
$r_1'/a_F\to-(n/2+j)\sqrt{1-q_j^2}$. Thus $r_1>|q|$ and $r_1'<0$
for large $x$. Moreover, $0<\mu_0<n/2$ by \eqref{eq:firstbound}, so
\[
 \frac{(r_1')^2-(q')^2-\mu_0q^2}{a_F^2}
 \longrightarrow (n/2+j)^2(1-2q_j^2)-\mu_0q_j^2
 >\frac{(n+4)^2-3n}{16}>0 .
\]
This proves \eqref{eq:fastcone} for large $x$ and hence for all $x$.

Let $M(t)=\|F(-t,\cdot)\|_a$. For large $t$, $r_1(-t)$ is increasing,
$r_1(-t)\le M(t)\le\sqrt2\,r_1(-t)$ and $M(t)=O(e^{(b-n/2)t})$.
Fix $b-n/2<\tau<b+1-n/2$ and choose $t_i\ge i$
maximizing $e^{-\tau t}M(t)$ on $[i,\infty)$. For
$G_i(t)=F(-t_i-t,\cdot)/M(t_i)$, we have
$\|G_i(0)\|_a=1$, $\|G_i(t)\|_a\le e^{\tau t}$ for $t\ge0$ and
$\|G_i(t)\|_a\le\sqrt2$ on each fixed compact interval in $(-\infty,0)$
for all sufficiently large $i$.

On fixed Euclidean annuli the functions
$|X|^{-n/2}G_i(-\log|X|,\cdot)$ are bounded in $L^2$ and solve
linear equations with potentials bounded by $C/|Y|$. Since the
potentials are bounded in $L^q$ for some $q>(n+2)/2$, a cutoff energy
estimate and Sobolev interpolation give local $H^1$ bounds.
Starting from the Sobolev exponent $2(n+2)/n$, an $L^h$ bound
gives an interior $W^{2,a}$ bound with $1/a=1/q+1/h$. At each
step we can decrease $1/h$ by any fixed number in $(0,2/(n+2)-1/q)$
until $a>(n+2)/2$. Thus a subsequence converges locally uniformly. Since $W_1$ and
$W_2$
both converge to $\Phi_p$ as $x\to-\infty$, the limit satisfies
\[
 G_{tt}=A_-G,\qquad A_-=L_{\Phi_p}+(b-n/2)^2,\qquad
 |(G(0),e)_a|\le\|G(0)-(G(0),e)_ae\|_a .
\]
By \eqref{eq:subindex}, all eigenvalues of $A_-$ except the first
are at least $(b+1-n/2)^2>\tau^2$. The bounds on $G$ at both ends
force the corresponding coefficients to vanish. Thus $G(0)$ is a
normalized first eigenfunction of $A_-$.

Write $G(0)=a_1e+a_2h$ with $h\perp e$, $\|h\|_a=1$. Then
$|a_1|\le|a_2|$. On the other hand, applying the first inequality
in \eqref{eq:cone} to $A_-$ with $h_x=0$, we have
$(A_-h,h)_a>(A_-e,e)_a$. Testing the eigenvalue equation for
$G(0)$ against $e$ and $h$ and eliminating the mixed term gives
\[
 \big((A_-h,h)_a-\lambda_-\big)a_2^2
 =\big((A_-e,e)_a-\lambda_-\big)a_1^2,
\]
where $\lambda_-$ is the first eigenvalue of $A_-$. Since
$(A_-e,e)_a\ge\lambda_-$, we obtain $|a_2|<|a_1|$, a contradiction.

This proves uniqueness for a given limit in \eqref{eq:fastdecay}.
For any two such solutions, set $M_i=\int_{\HH^n}u_i^p\dd\xi$.
Since $\int_{\HH^n}(r^\alpha u_1\circ\delta_r)^p\dd\xi
=r^{\alpha+2-Q}M_1$, the required dilation is uniquely
determined by $r=(M_1/M_2)^{1/(Q-2-\alpha)}$.
\end{proof}

This completes the proof of Theorem~\ref{thm:global}.
\section{Critical asymptotics}\label{sec:critical}

Following Korevaar, Mazzeo, Pacard and Schoen
\cite[Section~4, Proposition~5]{KMPS}, we first determine the limit
up to translation in $x$ and then fix the phase. For the first step
we need a conservation law that does not require radial symmetry in $z$.

Let $u$ be as in Theorem~\ref{thm:critical-local} and put $p=\pc$,
$b=n/2$. In the coordinates \eqref{eq:coord}, set
\[
 V(x,\theta,\omega)=R^b u(\sqrt{s}\,\omega,t),\qquad
 x<0,\quad\omega\in\Sph^{2n-1}.
\]
Let $Tf(\omega)=\partial_\tau f(e^{i\tau}\omega)|_{\tau=0}$ and
denote by $\av{\cdot}$ the average in $\omega$.

\begin{proposition}\label{pr:critical-limits}
There is a unique $W\in\{\Phi\}\cup\{W_\gamma:0<\gamma<\gamma_*\}$
such that every sequence $x_j\to-\infty$ has a subsequence along which
$V(x+x_j,\theta,\omega)\to W(x+\tau,\theta)$ smoothly on compact
annuli in the original variables. The shift $\tau\in\R$ may depend
on the subsequence.
\end{proposition}

\begin{proof}
By \cite[Theorem~1.1]{XY}, $0<c_0\le V\le C_0$ for $x$ sufficiently
negative. For $x_j\to-\infty$, the translates $V(x+x_j,\theta,\omega)$
correspond to the rescaled solutions $u_{e^{x_j/2}}$.
Lemma~\ref{lem:annular} and Theorem~\ref{thm:global}\textup{(2)}
therefore give the stated convergence for some $W$. It remains to
show that $W$ is independent of the subsequence.

Since $|\nabla_Hu|^2=4s(u_s^2+u_t^2)+s^{-1}|\nabla_\omega u|^2-4u_tTu$,
the energy functional on an annulus is, up to a constant, the integral
of $\av{\mathcal L}$ in $x$ and $\theta$, where
\begin{align*}
 \mathcal L={}&\frac a2\big((V_x-bV)^2+V_\theta^2\big)
   +\frac{a}{8\sin^2\theta}|\nabla_\omega V|^2-\frac d{p+1}V^{p+1}\\
 &-\frac{a}{2\sin\theta}
        \big(\cos\theta\,(V_x-bV)-\sin\theta\,V_\theta\big)TV .
\end{align*}
Taking $\chi(x)V_x$ as a variation, with $\chi\in C_c^\infty(-\infty,0)$,
and integrating by parts in $x$, we obtain
\[
 0=\int\chi'(x)\int_0^\pi\av{\mathcal L-V_x\mathcal L_{V_x}}\dd\theta\dd x .
\]
Since $\av{VTV}=0$, the inner integral is
\begin{align}
 \mathscr H_{\rm full}(V;x)
 =\int_0^\pi\Big\langle&
 \frac a2\big(V_\theta^2+b^2 V^2-V_x^2\big)
 +\frac{a}{8\sin^2\theta}|\nabla_\omega V|^2\notag\\
 &+\frac a2 V_\theta\,TV
 -\frac{d}{p+1}V^{p+1}\Big\rangle\,d\theta .
 \label{eq:local-full-H}
\end{align}
Thus $\mathscr H_{\rm full}(V;x)$ is independent of $x$.
At either pole, smoothness in the original
variables gives $\nabla_\omega V=O(\sqrt{\sin\theta})$ and
$V_\theta=O((\sin\theta)^{-1/2})$. The same estimates hold for $V_x$.
These bounds are uniform along the convergent subsequence by
Lemma~\ref{lem:annular} and justify the calculation and passage
to the limit even for $n=1$.

Each limit $W(x+\tau,\theta)$ is independent of $\omega$, so
\eqref{eq:local-full-H} reduces to \eqref{eq:intro-H} in the limit.
By conservation, $\mathscr H_{\rm full}(V;x)=\mathscr H(W)$ for all $x<0$.
Since $\mathscr H(W_\gamma)$ increases strictly from $0$ to
$\mathscr H(\Phi)$, this value determines $W$ uniquely.
\end{proof}

Although $W$ is independent of $\omega$, the error need not be.
We also treat $U_p$ in the following lemma for use in
Section~\ref{sec:subasymptotics}.

\begin{lemma}\label{lem:angular-rigidity}
Let $\ps<p\le\pc$. For $p=\pc$, let $U=U(s,t)$ satisfy
\eqref{eq:dglobal}. For $p<\pc$, let $U=U_p$. If
\[
 -\Lap v=pU^{p-1}v,\qquad \av v=0,\qquad |v|\le C\rho^{-\alpha}
 \quad\text{in }\HH^n\setminus\{0\},
\]
then $v=0$. The average is taken in $\omega$ at fixed $(s,t)$.
\end{lemma}

\begin{proof}
For $\ps<p\le\pc$, let $\eta=b-n/2$ and $\Delta=\partial_{ss}+\partial_{tt}$.
We first note that $\Delta\log U>0$ for $s>0$.
For $p=\pc$, substituting $V=s^{n/2}U$ in \eqref{eq:G} and using
$-4s\Delta U-4nU_s=U^p$, we obtain $4s^2\Delta\log U=G>0$.
For $p<\pc$, $\log U=-b\log R+\log\Phi_p(\theta)$.
Thus $R^2\Delta\log U=(\log\Phi_p)_{\theta\theta}>0$
by Lemma~\ref{lem:fastpositive} and symmetry.

For $f\in C_c^\infty(\HH^n\setminus\{0\})$ with $\av f=0$, we claim that
\begin{equation}\label{eq:angular-form}
 \int |\nabla_H f|^2\dd\xi\ge
 \pc\int\left[ U^{p-1}+4s\left(\frac{\Delta\log U}{n+1}
                     +\frac{\eta^2}{R^2}\right)\right]|f|^2\dd\xi .
\end{equation}
Expand $f$ in spherical harmonics of degree $k\ge1$, choosing a basis
in which $T$ acts by $im$, $|m|\le k$. For each coefficient write
$F=s^{n/2}f_{km}$ and $D_t=\partial_t-im/(2s)$. Using the formula
for $|\nabla_H f|^2$ in the proof of Proposition~\ref{pr:critical-limits}
and integrating by parts in $s$, we find
that the contribution of $f_{km}$ is, up to a common constant,
\[
 \int_{s>0}\left[4(|F_s|^2+|D_tF|^2)
  +\{n(n-2)+k(k+2n-2)-m^2\}\frac{|F|^2}{s^2}\right]\dd s\dd t .
\]
Here $dz$ is a constant multiple of $s^{n-1}\dd s\dd\omega$.
We may first cut off near $s=0$ and then pass to the limit, since
$\av f=0$ implies $f=O(\sqrt{s})$ there.

Set $\kappa=1-1/(n+1)^2$. Writing $F=|F|e^{i\varphi}$
and completing the square in the derivatives of $\varphi$, we have
\[
 |F_s|^2+|D_t F|^2\ge\kappa|\nabla |F||^2
                   +\frac{2}{n+1}|\operatorname{Im}(\overline{F_s}D_t F)|
\]
almost everywhere. Since $[\partial_s,D_t]=im/(2s^2)$, integration
by parts gives
\[
 2i\operatorname{Im}\int\overline{F_s}D_tF\dd s\dd t
    =-\int\overline F[\partial_s,D_t]F\dd s\dd t
    =-\frac{im}{2}\int\frac{|F|^2}{s^2}\dd s\dd t .
\]
Thus the mixed term contributes at least
$\frac{2|m|}{n+1}\int |F|^2/s^2$. By concavity in $|m|$,
\[
 k(k+2n-2)-m^2+\frac{2|m|}{n+1}\ge 2n-2+\frac{2}{n+1} .
\]
Indeed it suffices to consider $|m|=0,k$. Thus the contribution
of $f_{km}$ is bounded below by
\[
 \kappa\int_{s>0}\left(4|\nabla |F||^2
                         +(n^2-1)|F|^2/s^2\right)\dd s\dd t .
\]
Let $H_0=s^{(n+1)/2}U^{\ps}$ and $H=R^{\ps\eta}H_0$.
For $p<\pc$, we have $H_0=R^{-\ps\eta}(\sin\theta)^{(n+1)/2}\Phi_p^{\ps}$.
Hence $H$ is independent of $R$ and the polar coordinate formula gives
$\Delta H/H=\Delta H_0/H_0-(\ps\eta)^2/R^2$.
This identity also holds for $p=\pc$, since $\eta=0$.
Using the equation for $U$, we obtain
\[
 \frac{\Delta H_0}{H_0}
 =\frac{n^2-1}{4s^2}-\frac{(\ps)^2 U^{p-1}}{4s}-\ps(\ps-1)\Delta\log U .
\]
Since $\kappa (\ps)^2=\pc$, it follows that
\[
 \kappa\left(-4\frac{\Delta H}{H}+\frac{n^2-1}{s^2}\right)
 =\pc\left(\frac{U^{p-1}}s+\frac4{n+1}\Delta\log U+\frac{4\eta^2}{R^2}\right).
\]
Writing $|F|=H(|F|/H)$ and integrating by parts, we have
$\int|\nabla |F||^2=\int H^2|\nabla(|F|/H)|^2-\int(\Delta H/H)|F|^2$.
Substituting the above identity and summing over $k,m$, we get
\eqref{eq:angular-form}.

Choose $\chi\in C_c^\infty(-2,2)$ with $\chi=1$ on $[-1,1]$.
Set $\chi_L(x)=\chi(x/L)$ and $f=\chi_L R^\eta v$. Then $\av f=0$.
Testing the equation for $v$ by $\chi_L^2 R^{2\eta}v$ and using
$|\nabla_H x|^2=4s/R^2$, we obtain
\[
 \int (|\nabla_H f|^2-pU^{p-1}f^2)\dd\xi
 =4\int\frac{s}{R^2}(\chi_L'+\eta\chi_L)^2 R^{2\eta}v^2\dd\xi .
\]
By Young's inequality, $(\chi_L'+\eta\chi_L)^2\le
\pc\eta^2\chi_L^2+C|\chi_L'|^2$. Combining this with
\eqref{eq:angular-form} and cancelling $4\pc\eta^2\int (s/R^2)f^2\dd\xi$
on both sides, we have, since $p\le\pc$ and $R^\eta|v|\le C\rho^{-n}$,
\[
 \int s\Delta\log U\, f^2\dd\xi
 \le\frac C{L^2}\int_{L<|\log\rho^2|<2L}\rho^{-Q}\dd\xi\le\frac C L .
\]
Letting $L\to\infty$ and using $\Delta\log U>0$ for $s>0$, we obtain
$v\equiv0$ by continuity.
\end{proof}

We return to $p=\pc$ and use Lemma~\ref{lem:angular-rigidity}
to classify the Jacobi fields of at most linear growth in $x$.
For $U=\rho^{-n}W(x,\theta)$,
we call $J$ a Jacobi field at $W$ if
\[
 -\Lap\big(\rho^{-n}J(x,\theta,\omega)\big)=pU^{p-1}\rho^{-n}J(x,\theta,\omega).
\]

\begin{lemma}\label{lem:local-Jacobi}
Suppose $|J|\le C(1+|x|)$. If $W=W_\gamma(x+\tau,\theta)$, then
$J$ is a linear combination of $\partial_x W_\gamma(x+\tau,\theta)$
and $\partial_\gamma W_\gamma(x+\tau,\theta)$, where the derivative
in $\gamma$ is taken with $x$ and $\tau$ fixed.
If $W=\Phi$, then
\[
 J=(A\cos(\omega_0 x)+B\sin(\omega_0 x))e_0(\theta),
\]
where $-\omega_0^2$ and $e_0$ are the first eigenvalue and the normalized positive first eigenfunction of $L_\Phi$.
\end{lemma}
\begin{proof}
We first prove that $J$ is independent of $\omega$ and symmetric
about $\theta=\pi/2$. Let $K$ be either $J-\av J$ or the odd part
of $\av J$ with respect to the equator. Both are Jacobi fields by
unitary invariance and the evenness of $U$ in $t$.

Suppose $K\not\equiv0$. Let $x_j$ be a maximum point of
$e^{-|x|/j}\|K(x,\cdot)\|_\infty$. Then
\[
 K_j(x,\cdot)=\frac{K(x+x_j,\cdot)}{\|K(x_j,\cdot)\|_\infty},
 \qquad \|K_j(x,\cdot)\|_\infty\le e^{|x|/j}.
\]
By interior estimates, a subsequence converges to a bounded Jacobi
field at a translate of $W$, of norm one at $x=0$. Denote the limit
again by $K$ and the corresponding solution by $U$. If $\av K=0$,
Lemma~\ref{lem:angular-rigidity} applied to $\rho^{-n}K$ gives
$K=0$, a contradiction.

In the remaining case $K$ is independent of $\omega$ and satisfies
$K(x,\pi-\theta)=-K(x,\theta)$.
On $0<\theta<\pi/2$, $Z=-R^b U_t>0$ is a Jacobi
field by Lemma~\ref{lem:subcentral}. For any cutoff $\eta$ compactly
supported in this half strip, the equations for $K$ and $Z$ give
\[
 \int aZ^2|\nabla(\eta K/Z)|^2\dd x\dd\theta
     =\int aK^2|\nabla\eta|^2\dd x\dd\theta .
\]
The cutoff error at the equator is $O(\epsilon)$ since $K=0$ there.
At the pole we use a cutoff linear in $\log\theta$ between $\epsilon^2$
and $\epsilon$, with error $O(1/|\log\epsilon|)$ for fixed $x$ support. By Fatou's lemma the resulting inequality holds for
$\eta=\chi(x/L)$. The right hand side is $O(L^{-1})$, so $K/Z$ is
constant. Since $e^x Z$ is positive and periodic or independent of
$x$, boundedness of $K$ gives $K=0$, a contradiction.

It remains to consider Jacobi fields that are radially symmetric
in $z$ and even in $t$. For $W_\gamma$,
Proposition~\ref{th:cone} implies that this space has dimension at
most two. Both $\partial_xW_\gamma$ and $\partial_\gamma W_\gamma$
are Jacobi fields of at most linear growth, as follows by differentiating
the periodicity relation. The first variation of \eqref{eq:intro-H}
vanishes on the former and is strictly positive on the latter by
Proposition~\ref{pr:ham}. Hence they form a basis.

For $\Phi$, expand $J$ in the eigenfunctions of $L_\Phi$.
Each coefficient satisfies $f''=\lambda f$. The growth assumption
at both ends excludes all positive eigenvalues, which proves the lemma.
\end{proof}

We shall use Lemma~\ref{lem:local-Jacobi} to show
that there exist constants $\sigma_\infty\in\R$
and $\delta>0$ such that
\[
 V(x,\theta,\omega)=W(x+\sigma_\infty,\theta)
 +O(e^{\delta x/2})
 \quad\text{as }x\to-\infty.
\]
See also \cite[Proposition~4.1]{JLX} for the
boundary Yamabe equation.

\begin{proof}[Proof of Theorem~\ref{thm:critical-local}]
Take $W$ from Proposition~\ref{pr:critical-limits}.
For $j\ge2$, let $I_j=[-j-1,-j+1]$ and set
\[
 d_j=\min_\sigma\|V-W(\cdot+\sigma,\theta)\|_{L^\infty(I_j)},
 \qquad D_j=\sup_{k\ge j}d_k ,
\]
where the supremum in the norm is also taken over all angles.
Choose a minimizing phase $\sigma_j$ modulo the least period, and
set $\sigma_j=0$ if $W=\Phi$. Since every subsequential limit is
a translate of $W$, compactness gives $d_j\to0$. Moreover,
\begin{equation}\label{eq:local-neighbor}
 \operatorname{dist}(\sigma_j,\sigma_{j+1})\le C(d_j+d_{j+1}).
\end{equation}
In the periodic case the overlap has length one. On such an interval
distinct translates cannot agree by Proposition~\ref{th:cone}, and
$W_x$ cannot vanish identically. Thus \eqref{eq:local-neighbor} follows
by compactness when the distance between the phases modulo the least
period is bounded away from zero, and by Taylor expansion when it is small.

We claim that for some positive integer $L$,
\begin{equation}\label{eq:local-envelope}
 D_{j+L}\le\tfrac12D_j\qquad\text{for all sufficiently large }j .
\end{equation}
Suppose otherwise. For each $L$ choose $j\ge L$ and $k\ge j+L$
such that $d_k>D_j/2$. Then $d_{k+m}<2d_k$ for
$|m|\le L$. Set
\[
 W_k(x,\theta)=W(x-k+\sigma_k,\theta),\qquad
 J_k=\frac{V(x-k,\theta,\omega)-W_k(x,\theta)}{d_k}.
\]
Summing \eqref{eq:local-neighbor} and using the boundedness of $W_x$,
we obtain
\[
 \sup_{|x+m|\le1}|J_k|\le C(1+|m|),\quad |m|\le L,\qquad
 \sup_{|x|\le1}|J_k|=1 .
\]
As $L\to\infty$, applying interior estimates on fixed annuli in $\HH^n$
to the linear equation satisfied by $\rho^{-n}J_k$, we obtain
$(W_k,J_k)\to(W_\infty,J)$ locally smoothly along a subsequence.
Here $W_\infty$ is a
translate of $W$ and $J$ is a Jacobi field at $W_\infty$ with
$|J|\le C(1+|x|)$ and $\sup_{|x|\le1}|J|=1$.

By the conservation law in the proof of Proposition~\ref{pr:critical-limits},
the quantity in \eqref{eq:local-full-H} at $x=0$ equals $\mathscr H(W)$
for both $W_k+d_k J_k$ and $W_k$. The estimates at the poles
justify Taylor expansion. By Lemma~\ref{lem:local-Jacobi}, if
$W=W_\gamma$, we have
$J=A\partial_xW_\infty+B\partial_\gamma W_\infty$. Dividing the
difference by $d_k$ and passing to the limit gives
$B\,\frac{d}{d\gamma}\mathscr H(W_\gamma)=0$, so $B=0$ by
Proposition~\ref{pr:ham}. It follows that
\[
 \|V-W(\cdot+\sigma_k+A\,d_k,\theta)\|_{L^\infty(I_k)}
 =o(d_k),
\]
contradicting the choice of $\sigma_k$.

If $W=\Phi$, then $J=(A\cos(\omega_0 x)+B\sin(\omega_0 x))e_0$.
The first variation at $\Phi$ vanishes by \eqref{eq:angular-intro} and
$\av{TJ_k}=0$. Dividing instead by
$d_k^2/2$, we obtain at $x=0$
\[
 0=\int_0^\pi\big[a(J_\theta^2+b^2J^2-J_x^2)-pd\Phi^{p-1}J^2\big]\dd\theta
   =-\omega_0^2(A^2+B^2),
\]
where we used $\int_0^\pi a e_0^2\dd\theta=1$. This contradicts
$\sup_{|x|\le1}|J|=1$ and proves \eqref{eq:local-envelope}.

By iteration $D_j=O(2^{-j/L})$. Summing \eqref{eq:local-neighbor},
we obtain a phase $\sigma_\infty$ such that
$\operatorname{dist}(\sigma_j,\sigma_\infty)=O(2^{-j/L})$.
In particular,
\[
 V(x,\theta,\omega)=W(x+\sigma_\infty,\theta)+O(e^{x\log 2/L})
 \qquad\text{as }x\to-\infty .
\]
Since $x=2\log\rho$, this gives \eqref{eq:crit-asymp} with
$\delta=2\log 2/L$. The limiting solution is unique by periodicity. This completes the proof of Theorem~\ref{thm:critical-local}.
\end{proof}

\section{Subcritical asymptotics}\label{sec:subasymptotics}

For the error estimate in \eqref{eq:sub-asymp}, we prove a Liouville
theorem for the equation linearized at $U_p$. By
Lemma~\ref{lem:angular-rigidity}, it suffices to consider the
spherical average in $z$.

\begin{lemma}\label{lem:subjacobi}
If $\ps<p<\pc$ and
\[
 -\Delta_H v=pU_p^{p-1}v\quad\text{in }\HH^n\setminus\{0\},
 \qquad \sup_{\xi\ne0}\rho^\alpha|v|<\infty,
\]
then $v=0$.
\end{lemma}

\begin{proof}
For each $A\in U(n)$, $v(Az,t)$ satisfies the same equation as $v$,
since $U_p$ is radially symmetric in $z$. Averaging over $U(n)$,
we see that $v-\av v$ satisfies the same equation and
$|v-\av v|\le C\rho^{-\alpha}$. Since its spherical average is zero,
Lemma~\ref{lem:angular-rigidity} gives $v=\av v$.

Write $v=R^{-b}V(x,\theta)$. Then $V$ is bounded and regular at the poles.
By \eqref{eq:subcyl}, $-V_{xx}+(2b-n)V_x+L_{\Phi_p}V=0$.
Let $L_{\Phi_p}\psi=\mu\psi$. Multiplying the equation for $V$
by $a\psi$ and integrating by parts in $\theta$, we obtain
\[
 -g''+(2b-n)g'+\mu g=0,\qquad g(x)=\int_0^\pi aV(x,\theta)\psi(\theta)\dd\theta .
\]
If $i\tau$ were a characteristic root with $\tau\in\R$, then
$\tau^2+\mu+i(2b-n)\tau=0$. Since $2b-n>0$, we would have $\tau=0$
and $\mu=0$, contradicting Lemma~\ref{lem:homogeneous}.
Thus $g\equiv0$ by boundedness on $\R$. By completeness of the
eigenfunctions, $V\equiv0$ and hence $v\equiv0$.
\end{proof}

\begin{proof}[Proof of Theorem~\ref{thm:sub-local}]
By \cite[Theorem~1.2(3)]{XY}, $c\le\rho^\alpha u\le C$ near the
origin. For any sequence $r_j\downarrow0$, Lemma~\ref{lem:annular}
gives a subsequence along which $u_{r_j}$
converges locally smoothly to a solution $U$ satisfying
$c\le\rho^\alpha U\le C$ in $\HH^n\setminus\{0\}$.
Since $\alpha<Q-2$, the lower bound implies that
$U(\xi)/\Gamma(\xi)\to\infty$ as $\rho(\xi)\to\infty$.
Thus Theorem~\ref{thm:global}\textup{(1)} gives $U=U_p$.
Since the limit is independent of the sequence, we have
\[
 u_r\longrightarrow U_p
 \quad\text{in }C^\infty_{\rm loc}(\HH^n\setminus\{0\})
 \quad\text{as }r\downarrow0.
\]

We claim that there exist $L,\epsilon>0$, depending only on $n,p$,
such that for any solution on $\{|\log\rho^2|<L\}$,
\[
 M:=\sup_{|\log\rho^2|<L}\rho^\alpha|u-U_p|\le\epsilon
 \quad\Longrightarrow\quad
 \sup_{\rho=1}|u-U_p|\le M/2.
\]
Suppose otherwise. Take $L=j$, $\epsilon=1/j$ and let $u_j$ violate
the estimate. Denote the corresponding supremum by $M_j$. Then $v_j=(u_j-U_p)/M_j$ satisfies
$-\Lap v_j=c_jv_j$, where
$c_j=p\int_0^1(tu_j+(1-t)U_p)^{p-1}\dd t$.
By positivity of $U_p$ and interior estimates, $c_j\to pU_p^{p-1}$
locally smoothly. Passing to a subsequence, $v_j$ converges locally
smoothly to a solution $v$ of the linearized equation with
$\rho^\alpha|v|\le1$ and $\sup_{\rho=1}|v|\ge1/2$, contradicting
Lemma~\ref{lem:subjacobi}.

Let $D(S)=\sup_{-\log\rho^2\ge S}\rho^\alpha|u-U_p|$.
The convergence on $\{\rho=1\}$ gives $D(S)\le\epsilon$ for large $S$.
Applying the claim to $u_r$ for each
$-\log r^2\ge S+L$, we obtain $D(S+L)\le D(S)/2$. Iteration gives
\eqref{eq:sub-asymp} with $\delta=2\log 2/L$. This completes the proof of Theorem ~\ref{thm:sub-local}.
\end{proof}

\paragraph{Acknowledgements}
The research of M.~Xu is supported by the China Postdoctoral Science Foundation (No.~2026M800552).
The research of H.~Yang is supported by NSFC
(No.~12671139 and No.~12301140).
The authors used AI-assisted tools, principally ChatGPT/Codex, for brainstorming and manuscript editing. AI output was not treated as a
mathematical authority. The authors independently verified all theorem statements, proofs, calculations, constants, citations, and final prose, and take full responsibility
for the contents of the paper.

\phantomsection

\noindent M.~Xu

\noindent School of Mathematical Sciences\\
Fudan University, Shanghai 200433, China \\
Email: \href{mailto:meiqing_xu@fudan.edu.cn}{\nolinkurl{meiqing_xu@fudan.edu.cn}}

\bigskip

\noindent H.~Yang

\noindent School of Mathematical Sciences\\
Shanghai Jiao Tong University, Shanghai 200240, China \\
Email: \href{mailto:hui-yang@sjtu.edu.cn}{\nolinkurl{hui-yang@sjtu.edu.cn}}

\end{document}